\documentclass[pdflatex,sn-mathphys-num]{sn-jnl}% Math and Physical Sciences Numbered Reference Style
\usepackage{graphicx}%
\usepackage{multirow}%
\usepackage{amsmath,amssymb,amsfonts}%
\usepackage{amsthm}%
\usepackage{mathrsfs}%
\usepackage[title]{appendix}%
\usepackage{xcolor}%
\usepackage{textcomp}%
\usepackage{manyfoot}%
\usepackage{booktabs}%
\usepackage{algorithm}%
\usepackage{algorithmicx}%
\usepackage{algpseudocode}%
\usepackage{listings}%

\theoremstyle{thmstyleone}%
\newtheorem{theorem}{Theorem}%  meant for continuous numbers
\newtheorem{lemma}{Lemma}

\theoremstyle{thmstyletwo}%
\newtheorem{example}{Example}%
\newtheorem{corollary}{Corollary}%
\theoremstyle{thmstylethree}%

\def\>{\rangle}
\newcommand{\diag}{{\rm diag} }

\newcommand{\esssup}{\text{ess sup} }

\newcommand{\bbP}{\mathbb{P}}
\newcommand{\T}{\mathbb{T}}
\newcommand{\C}{\mathbb{C}}
\newcommand{\N}{\mathbb{N}}

\newcommand{\Z}{\mathbb{Z}}
\newcommand{\cB}{\mathcal{B}}
\newcommand{\cS}{\mathcal{S}}
\newcommand{\cP}{\mathcal{P}}
\newcommand{\X}{\mathcal{X}}
\newcommand{\pc}{c(\mathbb{Z};\mathbb{C}^d)}
\newcommand{\pco}{c_0(\mathbb{Z};\mathbb{C}^d)}
\newcommand{\eljm}{l_1(\mathbb{Z};M_d(\C))}
\newcommand{\elpm}{l_p(\mathbb{Z};M_d(\C))}
\newcommand{\elp}{l_p(\mathbb{Z};\mathbb{C}^d)}

\newcommand{\elpt}{l_p(\mathbb{Z};\mathbb{C}^3)}
\newcommand{\eli}{l_{\infty}(\mathbb{Z};\mathbb{C}^d)}
\newcommand{\ELPM}{L_p(\mathbb{T}; M_d(\C))}
\newcommand{\ELJM}{L_1(\mathbb{T}; M_d(\C))}
\newcommand{\ELp}{L_p(\mathbb{T})}

\begin{document}

\title[Spectral non-self-adjoint block convolution operators]{Spectral non-self-adjoint block convolution operators}


\author*[]{\fnm{Ewelina} \sur{Zalot}}\email{zalot@agh.edu.pl}



\affil*[]{\orgdiv{Faculty of Applied Mathematics}, \orgname{AGH University of Krakow}, \linebreak \orgaddress{\street{al. A. Mickiewicza 30}, \city{Krakow}, \postcode{30-059},  \country{Poland}}}

%\affil[2]{\orgdiv{Department}, \orgname{Organization}, \orgaddress{\street{Street}, \city{City}, \postcode{10587}, \state{State}, \country{Country}}}

%\affil[3]{\orgdiv{Department}, \orgname{Organization}, \orgaddress{\street{Street}, \city{City}, \postcode{610101}, \state{State}, \country{Country}}}


\abstract{The paper deals with the spectral theory of a class of block non-self-adjoint convolution operators in Banach spaces. The conditions under which an operator belonging to the considered class is spectral in the sense of Dunford are established. Furthermore, we provide a spectral decomposition of such an operator with respect to a spectral chain and construct a spectral measure with respect to which the operator admits a canonical decomposition.}

\keywords{Spectral operators, Jordan decomposition, Chains, Laurent ope\-rators}


\pacs[MSC Classification]{47B40, 47B28, 47B35}

\maketitle

\section{Introduction}\label{sec1}

The work constitutes a continuation of research on spectral decompositions of a certain class of non-self-adjoint operators in Banach spaces. As is well known, the pioneer of the spectral theory of non-self-adjoint operators was N.~Dunford (\cite{dun2}; see also \cite{dun0, dun1}), who extended the classical spectral theory originating with J.~von Neumann (\cite{vonNeu0, vonNeu1}) to this class of operators. In the literature, the main directions in the development of Dunford's theory of spectral operators can be found in the works of C.~Ionescu Tulcea~\cite{tulcea}, who generalized the theory under discussion to certain locally convex spaces, and H.~H.~Schaefer \cite{sch0, sch1, sch2}, who considered spectral measures and scalar operators in locally convex spaces and exploited the connection between spectral properties and order properties. In turn, I.~Colojoară \cite{colo}, began his research into the theory of spectral operators by studying decomposable operators, followed by generalized spectral operators, and only later investigated spectral operators. The final line of development of this theory was initiated by C.~Foiaș \cite{Foias0}, and his class of decomposable operators, and subsequently described in a joint work with I.~Colojoară (\cite{colo-fo}, see also \cite{Sz-Nagy-Foias}). Detailed properties of spectral operators and spectral measures can also be found in references \cite{dunford3} and \cite{Sz-Nagy-Foias}, as well as in the publications cited within their extensive bibliographies.

The work is also grounded in the theory of spectral resolutions with respect to chains of projections developed by M.~S.~Livshits \cite{Livsic_1}, as well as in their generalizations to triangular representations of non-self-adjoint operators, which can be found in the monographs of M.~S.~Brodski\v{i} (\cite{Brodskii}; see also \cite{BrodskiiGokKr}). Extensions of this theory to Volterra operators are described in the papers by I.~Gohberg and M.~Krein \cite{gohkrein_1} and by I.~Gohberg, S.~Goldberg, and M.~A.~Kaashoek \cite{gohgold}.

Research related to our work can be found in the monographs \cite{Bur-Zwei} and \cite{CojStoch1, CojStoch2, zalot}, as well as in the works of M.~Rosenblum (\cite{Rosenblum_1, Rosenblum_2}) and L.~Rodman (\cite{Rodman}; see also \cite{ClanceyRodman}). In turn, R.~Vreugdenhil (\cite{Vreugdenhil_1, Vreugdenhil_2, Vreugdenhil_3, Vreugdenhil_4, Vreugdenhil_5}) studied non-self-adjoint block Wiener--Hopf type operators and Toeplitz operators with rational symbols. Of particular note is the research on convolution operators, especially Toeplitz operators, from the perspective of spectral theory, which can also be found in the works of A.~Böttcher and B.~Silbermann \cite{bottcher} and A.~Böttcher and S.M.~Grudsky \cite{bott_gruds}.

In this work, we continue the study of spectral decompositions for a certain class of non-self-adjoint convolution operators in Banach spaces. In the monograph \cite{zalot2}, we showed that every operator in this class admits a triangular decomposition with respect to a spectral chain. In the paper \cite{zalot3}, we investigated operators from this class that are scalar-type operators and admit an integral representation with respect to a spectral measure, whereas in the monograph \cite{zalot4} we constructed spectral measures for operators with circulant blocks. The main novelty of the present paper is that we pass from scalar-type block convolution operators to operators whose symbols possess nontrivial Jordan blocks. This leads to spectral operators, whose canonical decomposition contains both a scalar-type part and a nilpotent part. The main difficulty is the construction of the corresponding spectral measure.
In this paper, we prove that every block non-self-adjoint convolution operator associated with a block matrix of the following form:
\begin{equation*}
	\left[ \begin{array}{ccccc}
		\ddots & \vdots & \vdots & \vdots & \\
		\dots & A_{0} & A_{-1} & A_{-2} &  \dots  \\
		\dots & A_{1} & A_{0} & A_{-1} & \dots  \\
		\dots & A_{2} & A_{1} & A_{0} & \dots  \\
		& \vdots & \vdots & \vdots & \ddots
	\end{array} \right ],
\end{equation*}
where $A_j$ $(j = 0, \pm 1, \pm 2, \dots )$ are finite-dimensional matrices of the same size, whose symbol admits a pointwise constant Jordan decomposition, is spectral in the sense of Dunford. First, we constructed reducing chains for these operators and then obtained spectral measures with respect to which the operators admit canonical decompositions, i.e. they are spectral operators in the sense of Dunford. In this way, we generalize some results presented in \cite{naiman} (see also \cite{naiman-1, naiman-2} or \cite[Chapter 14]{Glaz}) and in \cite{zalot}.  Our motivation for these considerations comes from \cite{cojuhari} as well as \cite{cojuhari2}.

The paper is organized as follows: In Section 2, we first introduce the notion of chains in Banach spaces and the representation of operators with respect to chains. Next, we define a spectral measure and a spectral operator in the sense of Dunford, as well as the canonical decomposition of a spectral operator with respect to its spectral measure. Then we introduce the concept of a resolution of the identity defined on a family of smooth curves on the complex plane. Our main results are presented in Section 3. The first part contains the definition of a non-self-adjoint block convolution operator in a Banach space and relates such an operator to its symbol. Next, we establish conditions under which the considered operator is spectral. We also provide a spectral decomposition of such an operator with respect to a spectral chain and construct a spectral measure with respect to which the operator admits a canonical decomposition.

\section{Preliminaries}

In this section, we recall some results from the general theory of chains in Banach spaces. The material presented here is primarily taken from \cite{gohgold} and \cite{gohkrein_1}. We then outline some results on spectral measures, spectral operators, and resolutions of the identity in Banach spaces. This material is mainly taken from \cite{dun1} and \cite{dun2}.

In this work, $\cB(\X)$ denotes the algebra of all bounded operators on the Banach space $\X$. We use the symbol $\cP(\X)$ to denote the set of all \textit{projections} on $\X$ (i.e., the operators $P$ on $\X$ such that $P^2 = P$), on which we introduce a \textit{partial order} $\le$. We set $P_1 \le P_2$ if and only if $P_1P_2 = P_2P_1 = P_1$. We write $P_1 < P_2$ if $P_1 \le P_2$ and $P_1 \neq P_2$. For any projection $P \in \cP(\X)$, we have $O \le P \le I$, where $O$ and $I$ denote the zero and identity projections on $\X$, respectively.

Hereafter, $\bbP$ denotes a \textit{chain} on the Banach space $\X$, i.e., the set of projections  $P \in \cP(\X)$ that is linearly ordered with respect to the order $\le$ inherited from $\cP(\X)$ and such that $O, I \in \bbP$.
A chain $\bbP$ is called \textit{reducing} for an operator $A$, if $AP = PA$ for all $P \in \bbP$. In this case, the operator $A$ is diagonal with respect to the chain $\bbP$, and it admits the following integral representation: 
\begin{equation*}%\label{1.2:diag_calk_lan}
	A = \int_{\bbP} (dP)A(dP).
\end{equation*}

Next, let $S$ be a non-empty subset of the complex plane $\C$, and let $\cB$ be a $\sigma$-algebra of subsets of $S$. Recall that a \textit{spectral measure} is a map $E \colon \cB \to \cP(\X)$ that is countable additive, i.e., whenever $\delta = \bigcup_{n=1}^{\infty} \delta_n \in \cB$, where $\delta_n \cap  \delta_m = \emptyset$ for $n \neq m$, and $\delta_n \in \cB $ $(n, m \in \N)$, it follows that 
\begin{equation}\label{1:przel_addyt_E}
	E(\delta) = s-\sum\limits_{n=1}^{\infty} E(\delta_n),
\end{equation}
and satisfies the completeness condition $E(S) = I$. The convergence of the series \eqref{1:przel_addyt_E} means convergence in the strong topology. Moreover, the spectral measure is bounded (\cite{pettis_1}).

Let $\cB$ denote the Borel $\sigma$-algebra of subsets of the complex plane $\C$. A bounded operator $A$ acting on the Banach space $\X$ is said to be \textit{spectral} if there exists a spectral measure $E \colon \cB \to \cP(\X)$, such that 
\begin{equation*}
E(\delta)A = A E(\delta)
\end{equation*}
and
\begin{equation*}
\sigma\left( A|{E(\delta)\X}\right) \subset \overline{\delta}
\end{equation*}
for every $\delta \in \cB$. Here, $A|{E(\delta)\X}$ denotes the restriction of $A$ to the subspace $ E(\delta)\X$. 

A bounded operator $A$ on $\X$ is spectral if and only if it admits the following \textit{canonical decomposition}
\begin{equation}\label{1:rozkl_op_spektr}
	A = S + N,
\end{equation}
into a \textit{scalar part}, i.e., a \textit{scalar--type} operator $S$ of the form
\begin{equation*}%\label{1:op_skalarny}
	S = \int_{\C} \lambda \, dE,
\end{equation*}
and a \textit{quasi-nilpotent part}, i.e., a quasinilpotent operator $N$ commuting with $S$. A~spectral operator $A$ is said to be of type $l$ ($l \in \N$) if
\begin{equation*}
	N^{l+1} = 0.  
\end{equation*}

Finally, we will recall the notion of resolutions of the identity (see \cite{zalot2}) on a family of smooth curves, which are closely related to spectral measures.

Let $(\Gamma_k)_{k=1}^{n}$ be a finite family  of smooth (or piece-smooth) curves on the complex plane $\C$ and let
\begin{equation*}
	\Gamma = \bigcup_{k=1}^n \Gamma_k.
\end{equation*}
Additionally, on each curve $\Gamma_k$, we fix an orientation. Then the set $\Gamma$ becomes an ordered set of points in the complex plane. Next, we introduce an order relation $\prec$ on $\Gamma$ in such a way that, for any points $\nu$ and $\mu$ in $\Gamma$, the relation $\nu \prec \mu$ means that either $\nu$ belongs to a curve with a smaller index than $\mu$, or $\nu$ and $\mu$ lie on the same curve, with $\nu$ preceding $\mu$ in the chosen (positive) direction. Denote the beginning of $\Gamma_1$ by $\alpha$ and the end of $\overline \Gamma_n$ by $\beta$.  
A~left-side closed interval  $\left[ \nu, \mu \right) \subset \Gamma$ is defined as follows:
\begin{equation*}
	\left[ \nu, \mu \right) = \left\{\zeta \in  \Gamma \colon \nu \prec \zeta \prec \mu \ \vee \ \zeta = \nu \right\}, \quad \nu, \mu \in  \Gamma.
\end{equation*}

We say that a one-parameter family of projections $\left(E_{\nu}\right)_{\nu \in \Gamma}$  is a~\textit{resolution of the identity} on $\Gamma$ in the Banach space $\X$ if 
		\begin{equation*}
			E_{\nu} \le E_{\mu}
		\end{equation*}
for every $\nu, \mu \in \Gamma$	such that $\nu \prec \mu$, 
		\begin{equation*}
			E_{\mu} := s - \lim\limits_{\nu \to  \mu-0} E_{\nu}
		\end{equation*}
for every $\mu \in \Gamma,$ and	
		\begin{equation*}
			E_{\alpha} := s - \lim\limits_{\nu \to  \alpha + 0} E_{\nu} = O, \quad E_{\beta} := s - \lim\limits_{\nu \to  \beta - 0} E_{\nu} = I.
		\end{equation*}
The expression $\nu \to \mu$ means that $\nu$ approaches $\mu$ along a curve contained in $\Gamma$. 

Let $\delta = \left[\nu, \mu \right) \subset \Gamma$ and define
\begin{equation*}
	E(\delta) := E_{\mu} - E_{\nu}.
	\end{equation*}
If, in addition, there exist positive constants $m$ and $M$ such that
\begin{equation*}%\label{war_kraty}
	m \sum \limits_k \|E(\delta_k)g\|  \le  \|g\|  \le M \sum \limits_k \|E(\delta_k)g\|
\end{equation*} 
for every $g \in \X$ and every decomposition of $\Gamma$ into pairwise disjoint open intervals $\delta_k$ $(\delta_k \subset \Gamma)$, then the spectral resolution is continuous (see Theorem~1 in \cite{zalot2}).

As mentioned earlier, spectral resolutions are related to spectral measures. Clearly, the function $E_{\nu}$ defined by 	
\begin{equation*}
	E_{\nu} := E([\alpha, \nu)), \quad \nu \in {\Gamma},
\end{equation*}
where $E: \cB \to \cB(X)$ is a spectral measure defined on the $\sigma$-algebra of Borel subsets of $\Gamma$, is a resolution of the identity on ${\Gamma}$.
Conversely, if the Carath\'eodory condition holds for the space under consideration (see \cite{DiestelFaires,kupka}) and a resolution of the identity is given, then one can construct a spectral measure by first defining an additive function on intervals and subsequently applying the Carath\'eodory--Lebesgue extension procedure \cite{halmos}.

\section{Spectral convolution operators}

This section contains the main result of the paper, establishing the spectral resolution of spectral convolution operators. It is devoted to the construction of the spectral measure via the canonical decomposition with respect to reducing spectral chains for such operators.

\subsection{Block convolution operators}

We denote by $\elp$ $(1 \le p \le \infty)$ the Banach space of all $\C^d$-valued sequences $u=(u_n)$, $u_n \in \C^d$ ($n \in \Z$), such that 
\begin{equation*}
	\|u\|_{\elp}:= \left(\sum_{n \in \Z} |u_n|^p \right)^{\frac{1}{p}}<\infty, \quad 1 \le p < \infty,
\end{equation*} 
and
\begin{equation*}
	\|u\|_{\infty} := \sup_{n \in \Z} |u_n| < \infty, \quad p = \infty.
\end{equation*} 
Similarly, we define the spaces $\elpm$ $(1 \le p \le \infty)$, where instead of $\C^{d}$ we consider the space $M_{d}(\C)$ of all $d \times d$ complex matrices ($d \in \mathbb{N})$). The symbol $| \cdot |$ denotes the usual norms in $\C^{d}$ and $M_{d}(\C)$.

Let 
\begin{equation*}%\label{test}
\T = \{z \in \C: |z| = 1\},
\end{equation*}
and let $\tau$ denote the normalized Lebesgue measure, i.e.,
\begin{equation*}
d \tau := \frac{1}{2 \pi i} \frac{d z}{z}.
\end{equation*} 
Then $\ELp$ is the Banach space of all measurable functions $u$ such that
\begin{equation*}
	\|u\|_p^p := \int_{\T} |u(z)|^p d \tau < \infty, \quad 1 \le p < \infty,
\end{equation*}
and
\begin{equation*}
	\|u\|_{\infty} := \esssup_{z \in \T} |u(z)| < \infty, \quad p = \infty.
\end{equation*}
Moreover, $\ELPM$ denotes the space of all measurable $d \times d$  matrix-valued functions whose entries belong to $\ELp$.

Assume that $\X$ is one of the sequence spaces: $\elp  (1 \le p < \infty)$, $\pco$, $\pc$, $\eli$. Let $A = (A_n)$ be a sequence from $\eljm$, that is,
\begin{equation}\label{2.1:war_zb}
	\|A\| = \sum \limits_{n = - \infty}^{\infty} |A_n| < \infty.
\end{equation}
We define the convolution operator $A: \X \to \X$ by
\begin{equation}\label{2.1:op_splot}
	A u = A*u = \bigg(\sum_{k=-\infty}^{\infty} A_{n-k} u_k \bigg)_{n=-\infty}^{\infty}, \quad u = (u_k) \in \X.
\end{equation}
Denoting by $S$ the block shift operator, i.e.,
\begin{equation*}%\label{2.1:op_przes}
	S u = (u_{n-1}), \quad u = (u_n)\in \X,
\end{equation*}
the operator $A$ admits the formal expansion
\begin{equation*}\label{2.1:splot_przes}
	A  = \sum_{n=-\infty}^{\infty} A_{n} S^n,
\end{equation*}
where the series converges in the operator norm due to \eqref{2.1:war_zb}. Equivalently, $A$ is the operator represented by the block Laurent matrix
\begin{equation*}\label{2.1:mac_laurent}
	\left[ \begin{array}{ccccc}
		\ddots & \vdots & \vdots & \vdots & \\
		\dots & A_{0} & A_{-1} & A_{-2} &  \dots  \\
		\dots & A_{1} & A_{0} & A_{-1} & \dots  \\
		\dots & A_{2} & A_{1} & A_{0} & \dots  \\
		& \vdots & \vdots & \vdots & \ddots
	\end{array} \right ],
\end{equation*}
whose entries are matrices of the form $A_{jk} = A_{j-k}$ $(j, k = 0, \pm 1, \pm 2, \dots)$. Hence, the operator $A$ is associated with its {\textit{symbol}}, i.e., the matrix-valued function 
\begin{equation} \label{2.1:def_mac}
	A(z) = \sum \limits_{n = - \infty}^{\infty} A_n z^n, \quad z \in \mathbb{T}.
\end{equation}
Since condition \eqref{2.1:war_zb} holds, the function $A(z),$ $z \in \T,$ defined by \eqref{2.1:def_mac} is given by an absolutely convergent Fourier series whose coefficients satisfy
\begin{equation*}\label{2.1:wspl_Fourier_znorm}
	A_n = \int_\T A(z) z^{-n} d \tau, \quad n \in \Z.
\end{equation*}
Observe that every convolution operator $A$ satisfying condition \eqref{2.1:war_zb}  corresponds uniquely to the function $A(z)$ defined by \eqref{2.1:def_mac}, and conversely. This paper also deals with bounded convolution operators whose symbols belong to the class
\begin{equation*}
	\cS^{d }_{p}(\T) := \{A(\cdot) \in \ELJM: \ A \in \cB(\X) \},
\end{equation*} 
consisting of all matrix-valued functions $A(\cdot)$ associated with bounded ope\-rators (see \cite{zalot2}). 

\subsection{Spectral decomposition and spectral measures} \label{sub_diag}

Let us consider the Laurent operator $A: \X \to \X$, defined by \eqref{2.1:op_splot}, satisfying the convergence condition \eqref{2.1:war_zb}, where $\X$ is one of the following spaces: $\elp$ $(1 \le p \le \infty)$, $\pco$, $\pc$. We shall additionally assume that the symbol $A(z),$ $z \in \T$, given by \eqref{2.1:def_mac}, of the operator $A$ has a constant Jordan decomposition at each point $z \in \T$. By this we mean a decomposition such that the matrix $A(z)$ has exactly $l$ eigenvalues $\lambda_k(z)$ $(k = 1, \dots, l)$ at each point $z \in \T$, the size of the Jordan block corresponding to the eigenvalue $\lambda_k(z)$ remains unchanged (equivalently, the multiplicity corresponding to $\lambda_k(z)$, denoted by $\kappa_k (z)$, is constant) and the functions $\lambda_k(z)$ $(k = 1, \dots, l)$ are continuous.

We now construct a spectral measure of $A$ with respect to which it admits a~canonical decomposition \eqref{1:rozkl_op_spektr}, based on the theory of spectral chains developed in \cite{zalot2}. 

Let $z \in \T$ and assume that, for every $z \in \T$, the matrix $A(z)$, viewed as an operator in $\C^d$, has exactly $l$ ($l \in \{1, \dots, d -1\} $) distinct eigenvalues $\lambda_k(z)$ $(k = 1, \dots, l)$ with multiplicities $\kappa_k (z)$ $(k = 1, \dots, l)$. Assume additionally that 
\begin{equation}\label{2.6:krotnosc}
	\kappa_k (z) := \kappa_k, \quad z \in \T, \quad k = 1, \dots, l,
\end{equation}
and, moreover, 
\begin{equation*}
	\sum_{k=1}^l \kappa_k = d.
	\end{equation*}
Under the above assumptions,
\begin{equation*}
	\det (A(z) - \lambda I ) = \prod_{k=1}^l (\lambda - \lambda_k(z))^{\kappa_k},
\end{equation*}
and the matrix $A(z)$ admits a Jordan decomposition (see \cite{horn}). Namely, there exist a Jordan matrix $J(z)$ with $l$ Jordan blocks of size $\kappa_k \times \kappa_k$ $(k = 1, \dots, l)$ and an invertible matrix $V(z)$ such that
\begin{equation} \label{2.6:rozkl_jordan}
	A(z) = V(z) J(z) (V(z))^{-1},
\end{equation}
where
\begin{equation*} %\label{2.6:jordan}
	J(z) = \left[ \begin{array}{cccc}
		J_1(z) & 0 &  \cdots &  0   \\
		0 & J_2(z) &  \cdots & 0    \\
		\vdots & \vdots  &  \ddots & \vdots    \\
		0 & 0 & \cdots &  J_l(z)     \\
	\end{array} \right ],
\end{equation*}
and $J_k(z)$ are Jordan blocks of the form
\begin{equation*} %\label{2.6:jordan_kl}
	J_k(z) = \left[ \begin{array}{ccccc}
		\lambda_k(z) & 1 & 0 & \cdots &  0   \\
		0 & \lambda_k(z) & 1 & \cdots & 0    \\
		\vdots & \vdots & \ddots &  \ddots & \vdots    \\
		0 & 0 &  & \lambda_k(z) & 1    \\
		0 & 0 & 0 & \cdots &  \lambda_k(z)     \\
	\end{array} \right ] \in M_{\kappa_k}(\C), \quad k = 1, \dots, l.
\end{equation*}
The columns of the matrix $V(z)$ are eigenvectors and generalized eigenvectors corresponding to $\lambda_k(z)$ $(k = 1, \dots, l)$, respectively. Moreover, they are linearly independent and form a basis of $\C^d$. Note that all the elements $\lambda_k$ and columns of $V(z)$ can be selected to be continuous functions of the variable $z \in \T$ (see \cite{ostrowski} and \cite{rellich}).

The matrix $J(z)$ can be represented also as a direct sum of it's blocks, i.e.,
\begin{equation*}
	J(z) = J_1(z) \oplus J_2(z) \oplus \dots \oplus J_l(z) = \bigoplus \sum_{k=1}^l J_k(z).
\end{equation*}
Furthermore, we denote
\begin{equation*}
	J_k(z) = D_k(z) + N_k, \quad k = 1, \dots l,
\end{equation*}
where
\begin{equation*}
	D_k(z) = \lambda_k(z)I_{\kappa_k}, \quad k = 1, \dots l,
\end{equation*}
and $I_{\kappa_k} \in M_{\kappa_k}(\C)$ denotes the identity matrix. The matrix $N_k$ is a nilpotent of the following form
\begin{equation*} %\label{2.6:jordan_kl}
	N_k = \left[ \begin{array}{ccccc}
		0 & 1 & 0 & \cdots &  0   \\
		0 & 0 & 1 & \cdots & 0    \\
		\vdots & \vdots & \ddots &  \ddots & \vdots    \\
		0 & 0 &  & 0 & 1    \\
		0 & 0 & 0 & \cdots &  0     \\
	\end{array} \right ] \in M_{\kappa_k}(\C), \quad (N_k)^{\kappa_k} = 0, \quad k = 1, \dots, l.
\end{equation*}

Jordan matrix $J(z)$ can be decomposed into the following sum of matrices
\begin{equation}\label{2.6:jordan_suma}
	J(z) = D(z) + N(z),
\end{equation}
where $D(z)$ is a diagonal matrix of the form
\begin{equation*}
	D(z) = \diag (\overbrace{\lambda_1(z), \dots, \lambda_1(z)}^{\kappa_1}, \dots, \overbrace{\lambda_k(z) \dots, \lambda_k(z)}^{\kappa_k}, \dots, \overbrace{\lambda_l(z) \dots, \lambda_l(z)}^{\kappa_l}),
\end{equation*}
and $N(z)$ is a quasinilpotent. 

Using the notation of a direct sum of matrices, $D(z)$ has the following form:
\begin{equation}\label{2.6:D(z)}
	D(z) = \bigoplus \sum_{k=1}^l D_k(z) = \bigoplus \sum_{k=1}^l \lambda_k(z)I_{\kappa_k}.
\end{equation}
Since
\begin{equation*}
	\lambda_k(z) \neq \lambda_j(z), \quad k \neq j, \ k, j = 1, \dots, l,
\end{equation*}
by condition \eqref{2.6:krotnosc}, we can define
\begin{equation*}
	N(z) := N, \quad z \in \T.
\end{equation*}
Hence, using the notation introduced above, we obtain
\begin{equation*}
	N = \bigoplus \sum_{k=1}^l N_k.
\end{equation*}
A direct calculation shows that $N^{\kappa} = O$ $(\kappa = \max \{\kappa_k, k = 1, \dots, l\})$ and
\begin{equation*}
	D(z)N = ND(z).
\end{equation*} 
By applying \eqref{2.6:jordan_suma} into formula \eqref{2.6:rozkl_jordan}, we obtain the following decomposition
\begin{equation}\label{2.6:rozkl_A(z)}
	A(z) = A_S(z) + A_N(z),
\end{equation}
for the matrix $A(z)$, where
\begin{align}
	\label{2.6:mac_A_S}	A_S(z) & =  V(z) D(z) (V(z))^{-1}, \\
\label{2.6:mac_A_N} 	A_N(z) & =  V(z) N (V(z))^{-1}.
\end{align}
Since $D(z)$ commutes with $N$, the direct calculations show that
\begin{align*}
	A_S(z)A_N(z) = A_N(z)A_S(z),
\end{align*}
and
\begin{align*}
	(A_N(z))^{\kappa} =  (V(z) N (V(z))^{-1})^{\kappa} = V(z) N^{\kappa} (V(z))^{-1} = O.
\end{align*}
In turn, by using \eqref{2.6:D(z)} and \eqref{2.6:mac_A_S}, we get
\begin{align}
	\nonumber A_S(z) & =  V(z) D(z) (V(z))^{-1} = V(z) \bigoplus \sum_{k=1}^l \lambda_k(z)I_{\kappa_k} (V(z))^{-1} \\
		\label{2.6:A_S}	& =  \sum_{k=1}^l \lambda_k(z) \, V(z)\left(O_{\kappa_1} \oplus \dots \oplus I_{\kappa_k} \oplus \dots \oplus O_{\kappa_l}\right) (V(z))^{-1}.
\end{align}
Let
\begin{equation*} %\label{2.6:vskok}
	\Delta P_{k} (z) :=V(z)\left(O_{\kappa_1} \oplus \dots \oplus I_{\kappa_k} \oplus \dots \oplus O_{\kappa_l}\right) (V(z))^{-1}, \quad k = 1, \dots, l,
\end{equation*} 
be the projections onto the $\kappa_k$-dimensional  subspaces of $\C^d$. Using the notation
\begin{equation*}
	\tilde I_k = O_{\kappa_1} \oplus \dots \oplus I_{\kappa_k} \oplus \dots \oplus O_{\kappa_l}, \quad k = 1, \dots, l,
\end{equation*}
the projections $\Delta P_{k} (z)$ are given by
\begin{equation} \label{2.6:vskok}
	\Delta P_{k} (z) := V(z)\tilde I_k (V(z))^{-1}, \quad k = 1, \dots, l.
\end{equation} 
Based on the relations $\left(\tilde I_k\right)^2 = \tilde I_k$ and $\tilde I_k \tilde I_n  = O$  $(k \neq n, \ k, n = 1, \dots, l)$ we obtain
\begin{align*}
	(\Delta P_{k} (z))^2 = \Delta P_k(z), \quad k = 1, \dots, l,
\end{align*}
and, for $k \neq n$ ($k, n = 1, \dots, l$), we have
\begin{align*}
	\Delta P_{k} (z) \Delta P_{n} (z) = O.
\end{align*}
Moreover, 
\begin{align*}
	\sum_{k=1}^l \Delta P_{k} (z) & = \sum_{k=1}^l  V(z) \tilde I_k (V(z))^{-1} = V(z) \sum_{k=1}^l \tilde I_k (V(z))^{-1} = V(z)I(V(z))^{-1} = I. 
\end{align*}
It is clear that $\Delta P_k(z)$ is a projection onto the eigenspace corresponding to the eigenvalue $\lambda_k(z)$ ($k = 1, \dots, l$), respectively. Hence, $\C^d$ decomposes into a direct sum of subspaces $\Delta P_k (z) \C^d $ $(k=1, \dots, l)$.

Therefore, by applying \eqref{2.6:vskok} to \eqref{2.6:A_S}, we obtain the explicit form of $A_S(z)$, i.e.,
\begin{equation}\label{2.6:rozkl_A_n(z)}
	A_S(z) =   \sum_{k=1}^l \lambda_k(z) \, \Delta P_k(z).
\end{equation}
Furthermore, from the properties of the projection $\Delta P_k (z)$ and using \eqref{2.6:vskok} and \eqref{2.6:rozkl_A_n(z)}, we can conclude that
\begin{equation*}\label{2.6:przem_A_n_DP}
	A_S(z) \Delta P_k(z) = \Delta P_k(z) A_S(z), \qquad k = 1, \dots, l.
\end{equation*}
Moreover, by using \eqref{2.6:mac_A_N}, \eqref{2.6:rozkl_A(z)} and \eqref{2.6:vskok}, we obtain
\begin{equation*} %\label{2.6:vskok}
	A_N(z) = V(z) \bigoplus \sum_{k=1}^l N_k (V(z))^{-1},
\end{equation*} 
and
\begin{align*}%\label{2.6:przem_A_N_DP_k}
	A_N(z) \Delta P_k(z) & = V(z) \bigoplus \sum_{k=1}^l N_k (V(z))^{-1} V(z)\tilde I_k (V(z))^{-1} \\
	& = V(z)\left(O_{\kappa_1} \oplus \dots \oplus N_k I_{\kappa_k} \oplus \dots \oplus O_{\kappa_l}\right)(V(z))^{-1}, \quad  k = 1, \dots, l.
\end{align*}
Using the notations
\begin{equation*}
O_{\kappa_1} \oplus \dots \oplus N_k I_{\kappa_k} \oplus \dots \oplus O_{\kappa_l} = N_k \tilde I_k, \quad k = 1, \dots, l,
\end{equation*}
we obtain
\begin{equation*}
	A_N(z) \Delta P_k(z) = V(z) \left(N_k \tilde I_k\right) (V(z))^{-1}, \quad k = 1, \dots, l,
\end{equation*}
and it is clear that
\begin{equation}\label{2.6:przem_A_N_DP_k}
	A_N(z) \Delta P_k(z) = \Delta P_k(z) A_N(z), \quad  k = 1, \dots, l.
\end{equation}
Moreover,
\begin{equation*}
	A(z) \Delta P_k(z) = V(z) \left(J_k \tilde I_k\right) (V(z))^{-1}, \quad k = 1, \dots, l,
\end{equation*}
and
\begin{equation*}%\label{2.6:przem_ADP_k}
	A(z) \Delta P_k(z) = \Delta P_k(z) A(z), \quad  k = 1, \dots, l.
\end{equation*}
Next, we define the following operators
\begin{equation} \label{2.6:vproj}
	P_k(z) = \sum\limits_{s=1}^k \Delta P_s(z), \quad k=1, \dots, l,
\end{equation}
which are the projections on $\C^d$ satisfying the following monotonicity condition:
\begin{equation}\label{2.6:vmonot}
	P_k(z)P_n(z) = P_k(z), \quad k < n, \ k = 1, \dots, l.
\end{equation} 
Hence, by using \eqref{2.6:vskok}, \eqref{2.6:vproj} and \eqref{2.6:vmonot}, we can conclude that the set
\begin{equation}\label{2.6:lan_skoncz}
	\pi(z): \quad  O = P_0 < P_1(z) < \dots < P_k(z)  < \dots < P_l(z) = I
\end{equation}
is a finite chain on $\C^d$ of projections $P_k(z)$ $(k = 0, \dots, l)$, which is reducing for $A(z)$, for each $z$ in~$\T$, i.e., 
\begin{equation*}\label{2.4:niezm_mac}
	P_k(z)A(z) = A(z) P_k(z), \quad z \in \T.
\end{equation*}
Obviously, $A(z)$ is the diagonal operator with respect to the chain $\pi(z)$, i.e., 
\begin{equation*} \label{2.6:vrozklad_mac}
	A(z) =  \sum\limits_{k=1}^{l} \Delta P_k(z) A(z) \Delta P_k(z), \quad z \in \T.
\end{equation*} 
Moreover, $A_S(z)$ is also diagonal with respect to $\pi(z)$, and
\begin{equation*}% \label{2.6:vrozklad_mac}
	A_S(z) =  \sum\limits_{k=1}^{l} \Delta P_k(z) A_s(z) \Delta P_k(z) = \sum\limits_{k=1}^{l} \lambda_k(z)\Delta P_k(z), \quad z \in \T.
\end{equation*}

We have proven the following lemma.

\begin{lemma} \label{2.2:lem} Let $A$ be the block  convolution operator defined by \eqref{2.1:op_splot}, for which condition \eqref{2.1:war_zb} is fulfilled. If the symbol \eqref{2.1:def_mac} of the operator $A$ has a constant Jordan decomposition at each point $z \in \T$,  then there exists a chain $\pi(z)$ defined by \eqref{2.6:lan_skoncz} in $\C^d$, reducing for $A(z)$. In other words, $A(z)$ is the diagonal operator with respect to the chain $\pi(z)$, and  
	\begin{equation*}
		A(z) = \sum\limits_{k=1}^{l} \Delta P_k(z) A(z) \Delta P_k(z), \quad z \in \T.
	\end{equation*}
\end{lemma}

Repeating the argumentation contained in the paper \cite{zalot} and by constructing the eigenvalues, eigenvectors, and generalized eigenvectors of the symbol $A(z),$ $z \in \T,$ so that they depend continuously on the variable $z$ (see \cite{ostrowski} and \cite{rellich}), we can conclude that $J(z)$, $A_S(z)$, $A_N(z)$, $V(z)$, $(V(z))^{-1},$ $z \in \T$, also represent continuous matrix-valued functions. Similarly, the matrix-valued functions $\Delta P_k(z)$, $z \in \T$, are continuous and hence represent the corresponding symbols of the projections
\begin{equation*}\label{2.3:delta_P_k_splot}
	\Delta P_k = \sum_{n = -\infty}^{\infty} (\Delta P_k)_n  S^n, \quad k = 1, \dots, l,
\end{equation*}
 on the space $\X$, where
\begin{equation*}\label{2.3:delta_P_k_wspl}
	(\Delta P_k)_n = \int_\T \Delta P_k (z) z^{-n} d \tau, \quad n \in \Z, \quad k= 1, \dots, l.
\end{equation*}
It is clear that $\Delta P_k  \Delta P_j = 0$ $(k \neq j, k, j = 1, \dots, l)$ and $\sum_{k=1}^l \Delta P_k = I$. Hence the space $\X$ admits the decomposition into a direct sum of subspaces
\begin{equation*}
	\X =  \X_1 \oplus \dots \oplus \X_l, 
\end{equation*}
where
\begin{equation*}
	\X_k := \Delta P_k \X, \quad k = 1, \dots, l. 
\end{equation*}
Based on Lemma \ref{2.2:lem} we conclude that the following chain 
\begin{equation*}
	\pi: \quad  O = P_0 < P_1 < \dots < P_k < \dots < P_l = I 
\end{equation*}
on $\X$, where 
\begin{equation*}
	P_k = \sum_{s=1}^k \Delta P_s, \quad k = 1, \dots, l,
\end{equation*}
is reducing for $A$ and $A_S$, respectively.

Next, repeating the argumentation contained in the paper \cite{zalot2} (see also \cite{zalot3}), we construct a spectral chain on the space $\X$ that reduces the operator $A$, so that $A$ admits a canonical representation with respect to it.
Denoting
\begin{equation*}
	\Gamma_k = \lambda_k(\T), \quad k = 1, \dots,l,
\end{equation*}
we consider a set
\begin{equation*}\label{c:Gamma}
	\Gamma = \bigcup_{k=1}^{l} \Gamma_k,
\end{equation*}
such that its closure $\overline \Gamma$ coincides with the spectrum of the operator $A$. Next, we transform the set $\Gamma$ into an ordered set of points in the complex plane. We introduce an ordering of the points $\nu = \lambda_k(e^{it_{\nu}}) \in \Gamma_k$, where $0 \le t_{\nu} < 2\pi$, corresponding to the increment of the argument $t_{\nu}$ on the interval $[0, 2\pi)$. Then we introduce the relation $\prec$ on $\Gamma$ by setting $\nu \prec \mu$ if either $\nu \in \Gamma_k$ and $\mu \in \Gamma_l$ with $k < l$, or $\nu, \mu \in \Gamma_k$ and $0 \le t_{\nu} < t_{\mu} < 2\pi$. The initial point of the curve $\Gamma_k$ is denoted by $\alpha_k = \lambda_k(e^{i0})$, and we define $\beta_k = \lambda_k(e^{2\pi i})$. We also allow the case of degenerate curves.

Let $\nu \in \Gamma$, i.e. $\nu \in \Gamma_k$ for $k \in \{1, \dots, l\}$. Determining $P_k(z)$, $\Delta P_k(z)$ ($k = 1, \dots, l$)  by \eqref{2.6:vskok}, \eqref{2.6:vproj}, respectively, we define the matrix-valued function
\begin{equation} 	\label{2.6:P_nu(z)}
P_{\nu}(z) = \sum\limits_{k=1}^{l}\chi_{[\alpha_1, \nu)}(\lambda_k(z)) \Delta P_{k}(z) 
 = P_{k-1} (z) + \chi_{[\alpha_k, \nu)}(\lambda_k(z)) \Delta P_{k}(z), \quad z \in \T.
\end{equation}
Obviously, $P_{\nu} (z)$ are projections on $\C^d$ satisfying the following conditions
\begin{align*}
	P_{\nu} (z)P_{\mu} (z) = P_{\mu} (z)P_{\nu} (z) = P_{\nu}(z), \quad \nu \prec \mu, \quad \nu, \mu \in \Gamma, \quad  z \in \T,
\end{align*}
and
\begin{equation*}
	P_{\alpha_1}(z) = O, \qquad  P_{\beta_l}(z) =  I, \quad z \in \T.
\end{equation*}
Next, by using \eqref{2.6:rozkl_A_n(z)} and \eqref{2.6:P_nu(z)}, we can conclude that for each $z \in T$
\begin{align*}
	A_S(z)P_{\nu} (z) & = \sum_{s=1}^{l} \lambda_s(z) \Delta P_s (z) P_{k-1}(z)  + \chi_{[\alpha_k, \nu)}(\lambda_k(z)) \sum_{s=1}^{l} \lambda_s(z) \Delta P_s(z) \Delta P_k(z) \\
	& = \sum_{s=1}^{k-1} \lambda_s(z) \Delta P_s(z)   + \chi_{[\alpha_k, \nu)}(\lambda_k(z)) \lambda_k(z) \Delta P_k (z) = P_{\nu} (z) A_S(z). 
\end{align*}
Therefore,
\begin{equation}\label{przem_A_S_Pnu}
	A_S(z)P_{\nu} (z) = P_{\nu}(z) A_S(z).  
\end{equation}
Similarly, by condition \eqref{2.6:przem_A_N_DP_k}, we obtain
\begin{align*}
	A_N(z)P_{\nu} (z) & = A_N(z)(P_{k-1}(z) + \chi_{[\alpha_k, \nu)}(\lambda_k(z)) \Delta P_k(z))  \\
	& = A_N(z) P_{k-1}(z)  + \chi_{[\alpha_k, \nu)}(\lambda_k(z)) A_N(z) \Delta P_k(z) \\
	& = P_{k-1}(z) A_N(z)   + \chi_{[\alpha_k, \nu)}(\lambda_k(z)) \Delta P_k(z) A_N(z) = P_{\nu} (z) A_N(z), \quad z \in \T. 
\end{align*}
Hence
\begin{align}\label{przem_A_Pnu}
	A(z)P_{\nu} (z) =  P_{\nu} (z) A(z), \quad z \in \T. 
\end{align}

The matrix-valued functions $A_S(z)$ and $A_N(z)$, $z \in \T$, are continuous, therefore they are the symbols of the corresponding convolution operators, denoted by $A_S$ and $A_N$, in $\X$, respectively. Hence,
\begin{align}\label{2.6:A_S_splot}
	A_S & = \sum_{n \in \Z} A_{S, n} \, S^n, 
\end{align}
where
\begin{align*}
	A_{S, n} = \int_{\T} A_S(z) z^{-n} d \tau, \quad n \in \Z,
\end{align*}
and
\begin{align}\label{2.6:A_N_splot}	
	A_N & = \sum_{n \in \Z} A_{N, n} \, S^n, 
\end{align}
where
\begin{align*}
	A_{N, n} = \int_{\T} A_N(z) z^{-n} d \tau, \quad n \in \Z. 
\end{align*}
Since each of the matrix-valued functions $P_{\nu} (z),$ $z \in \T,$ belongs to the class $\cS^{d }_{p}(\T)$, it follows it is the symbol of the convolution operator 
\begin{equation*}\label{2.2:P_nu_splot}	
	P_{\nu}  = \sum_{n \in \Z} P_{\nu, n}  S^n, \quad \nu \in \Gamma,
\end{equation*}
where $P_{\nu, n}$ are the Fourier coefficients of the following form
\begin{equation*}\label{2.2:P_nu_wspl}
	P_{\nu, n} = \int_{\T} P_{\nu}(z) z^{-n} d \tau, \quad n \in \Z.
\end{equation*}
Obviously
\begin{align*}%\label{2.2:P_nu_wspl}
	P_{\nu, n} & = \sum\limits_{k=1}^{l} \int_{\T} \chi_{[\alpha_1, \nu)}(\lambda_k(z)) \Delta P_{k}(z) z^{-n} d \tau\\
	& = \int_{\T} P_{k-1}(z) z^{-n} d \tau + \int_{\T} \chi_{[\alpha_k, \nu)}(\lambda_k(z)) \Delta P_{k}(z) z^{-n} d \tau, \quad n \in \Z.
\end{align*}
Applying the properties of the projections $P_{\nu} (z)$, we can deduce that $P_{\nu} $ represents projections $\left(P_{\nu}^2  = P_{\nu}, \nu \in \Gamma\right)$ on the space $\X$, and direct calculations show that the following conditions hold: 
\begin{equation*}
	P_{\nu}  P_{\mu} = P_{\nu}, \quad \nu \prec \mu, \quad \nu, \mu \in \Gamma,
\end{equation*}
and
\begin{equation*}
	P_{\alpha_1} = O, \quad P_{\beta_l} =  I.
\end{equation*}
Moreover, by using \eqref{przem_A_S_Pnu} and \eqref{przem_A_Pnu}, we can conclude that
\begin{align*} 
	& P_{\nu} A_S = A_S P_\nu, \quad \nu \in \Gamma, \\
	& P_{\nu} A = A P_\nu, \quad \nu \in \Gamma.
\end{align*} 
Therefore, we obtain the following chain
\begin{equation*} %\label{2.2:lancuch_splotowy}
	\bbP: \quad  O = P_{\alpha_1} <  P_{\nu} < P_{\mu} < P_{\beta_l}  = I, \quad \nu \prec \mu, \quad   \nu, \mu \in \Gamma,
\end{equation*}
defined on the space $\X$ which is, in view of \eqref{przem_A_S_Pnu} and \eqref{przem_A_Pnu},   reducing for the both block convolution operators $A_S$ and $A$ given by formulas \eqref{2.6:A_S_splot} and \eqref{2.1:op_splot}, respectively. Hence
\begin{align*}
	& A_S = \int_{\bbP} (dP)A_S(dP), \\
	& A = \int_{\bbP} (dP)A(dP).
\end{align*}
Next, using the theory of spectral chains in Banach spaces, we conclude that the operator $A$ admits the following decomposition
\begin{equation*}
	A = A_S + A_N,
\end{equation*}
with respect to the chain $\bbP$ onto the diagonal part $A_S$ and the quasinilpotent part $A_N$ such that $A_N^{\kappa} = O$, that commutes with $A_S$, i.e.,   
\begin{equation*}
	A_S A_N = A_N A_S.
\end{equation*}
Additionally, by using \eqref{przem_A_Pnu}, we get
\begin{equation*}
	\sigma( A| P_{\nu}\X) = \overline{ \{\lambda \in \Gamma:  \lambda \prec \nu\}}
\end{equation*}
and
\begin{equation*}%\label{2.3:sep_widma_symb}
	\sigma( A| (I - P_{\nu})\X) = \overline{ \{\lambda \in \Gamma:  \nu \prec \lambda\}}.
\end{equation*}

From the fact that the chain $\bbP$ is reducing for the operator $A$, it follows that $A$ admits a block-diagonal decomposition corresponding to the Jordan decomposition of matrices. The given condition, together with the separation of the spectrum of $A$, yields conditions analogous to those in the definition of a spectral operator. On the other hand, the decomposition into a sum of a diagonal operator and a nilpotent operator is an analogue of the canonical decomposition of an operator with respect to a spectral measure. Let us add that $A_S$ is an operator corresponding to a spectral-type operator, but with respect to the chain rather than a spectral measure.

We have proven the following lemma.

\begin{lemma} \label{lem_2} Let $A$ be the block convolution operator on $\X$ given by \eqref{2.1:op_splot}, whose elements satisfy \eqref{2.1:war_zb}. If the symbol $A(z)$, $z \in \T$, given by \eqref{2.1:def_mac}, of the operator $A$, has exactly $l$ distinct eigenvalues $\lambda_k(z)$ $(k = 1, \dots, l)$ at each point $z \in \T$, each with constant multiplicity $\kappa_k (z)$ $(k = 1, \dots, l)$, then:	
	\begin{itemize}\small
		\item[(i)] the operator $A$ is diagonal
		\begin{equation*}%\label{2.6:calka_A}
			A =  \int_{\bbP} (d P) A (d P)
		\end{equation*}
		with respect to the chain $\bbP$,	
		\item[(ii)] the operator $A$ admits a canonical decomposition
		\begin{equation*}
			A = A_S + A_N, \qquad A_S  A_N = A_N A_S
		\end{equation*}
		with respect to the chain $\bbP$, into a diagonal operator $A_S$, given by \eqref{2.6:A_S_splot}, i.e.,
		\begin{equation}\label{2.6:calka}
			A_S =  \int_{\bbP} (d P) A_S (d P),
		\end{equation}
		and a quasi-nilpotent operator $A_N$, given by \eqref{2.6:A_N_splot}, with respect to the chain $\bbP$,	such that $A_N^{\kappa} = O$.
		\item[(iii)] the spectrum of the restriction $A P_\nu$ of the operator $A$ to the subspace $P_\nu \X$ consists of the closure of the set of all points $\mu \in \Gamma$ preceding $\nu$, and the spectrum of the operator $(I-P_\nu)A$ on $(I-P_\nu) \X$ consists of the closure of all $\mu \in \Gamma$ following $\nu$.		
	\end{itemize}	
\end{lemma}

We now proceed to construct a spectral measure using the spectral chain $\bbP$, analogously to the construction described in paper \cite{zalot3}. The definition of the measure itself remains unchanged. The subtle difference from the measure in \cite{zalot3} lies in the use of the chain with different properties, which yields the canonical decomposition of the operator, rather than the diagonal decomposition considered in the cited work. Moreover, we prove that the operator $A$ is a spectral operator with respect to this measure, as opposed to a scalar-type operator in the cited work.

Denote
\begin{equation*}
	E_{\nu}(z) = P_\nu(z), \quad z \in \T,
\end{equation*} 
i.e., in general,
\begin{equation} \label{2.6:ve_nu}
	E_{\nu}(z) = \sum\limits_{k=1}^{l}\chi_{[\alpha_k, \nu)}(\lambda_k(z)) \Delta P_k(z), \quad \nu \in \Gamma, \quad  z \in \T.
\end{equation}
Obviously, $E_{\nu}(z)$ is a projection on the interval $[\alpha_1, \nu)$, i.e.,
\begin{equation*} %\label{2.5:ve_nu_mu}
	E[\alpha_1, \nu)(z) = E_{\nu}(z), \quad z \in \T.
\end{equation*}
Let 
\begin{equation*} %\label{2.5:ve_nu_mu}
	E[\nu, \mu)(z) := E_{\mu}(z) - E_{\nu}(z), \quad \nu \prec \mu, \quad \nu, \mu \in \Gamma
\end{equation*}
be the following matrix-valued function which, by using \eqref{2.6:ve_nu}, is expressed by 
\begin{equation*}\label{2.6:ve_nu_mu}
	E[\nu, \mu)(z) = \sum\limits_{k=1}^{l}\chi_{[\nu, \mu)}(\lambda_k(z)) \Delta P_k(z), \quad z \in \T.
\end{equation*}
Therefore, $E[\nu, \mu)(z)$ is the projection at each point $z \in \T$. Hence, the following matrix-valued function
\begin{equation*}\label{2.5:ve_delta}
	E(\delta)(z) = \sum\limits_{k=1}^{l}\chi_{\delta}(\lambda_k(z)) \Delta P_k(z), \quad z \in \T, \quad \delta \in \cB,
\end{equation*}
is bounded, countable additive on $\cB \subset 2^\Gamma$, and the following conditions hold
\begin{equation*}
	E(\Gamma_k)(z)  = \Delta P_k(z), \quad k = 1, \dots, l,  \quad z \in \T,
\end{equation*}
as a consequence of the properties of the characteristic function and projections $\Delta P_k$ $(k = 1, \dots, l)$. Moreover, from the commutative relations of the matrix-valued function $A(z)$ and projections $\Delta P_k(z)$ at each point $z \in \T$, we can conclude that for each $\delta \in \cB$, we have
\begin{equation*}\label{2.3:przem_symboli}
	A(z)E(\delta)(z) = E(\delta)(z)A(z), \quad z \in \T,  
\end{equation*}
and
\begin{equation}\label{2.3:iloczyn_symboli}
	A_S(z)E(\delta) = \sum\limits_{k=1}^{l}\chi_{\delta}(\lambda_k(z)) \lambda_k(z) \Delta P_k(z), \quad z \in \T.  
\end{equation}

Let $\delta \in \cB$. Each of the matrix-valued functions $E(\delta)(z),$ $z \in \T$, is the symbol of the convolution operator
\begin{equation}\label{2.5:miara_spektr_diag}
	E(\delta) = \sum_{n \in \Z} E_n(\delta)  S^n, \quad \delta \in \cB, 
\end{equation}
where $	E_n(\delta)$ are the Fourier coefficients 
\begin{equation*}
	E_n(\delta) =  \int_{\T} E(\delta)(z)z^{-n} d \tau =  \sum \limits_{k=1}^{l} \int_{\T} \chi_{\delta}(\lambda_k(z)) \Delta P_k(z)z^{-n} d \tau, \quad n \in \Z. 
\end{equation*}

From the properties of the function $E(\delta)(z),$ $z \in \T$, it follows that the function  $E: \cB \to \cB(\X)$ is the spectral measure for the convolution operator $A$. In addition, we obtain
\begin{equation*}
	E(\delta)  A = A  E(\delta), \quad \delta \in \cB,
\end{equation*}
and
\begin{equation*}
	E(\Gamma_k)  = \Delta P_k, \quad   k = 1, \dots, l.
\end{equation*}
In turn, condition \eqref{2.3:iloczyn_symboli} implies that
\begin{equation*}
	\sigma(E(\delta)  A  E(\delta)) = \sigma(A  E(\delta)) = \overline{\delta}, \quad \delta \in \cB.
\end{equation*}
What is more, in view of \eqref{przem_A_S_Pnu}, we obtain 
\begin{equation*}
	E(\delta)  A_S = A_S  E(\delta), \quad \delta \in \cB.
\end{equation*} 
Based on Lemma \ref{lem_2} and using the definition of the integral \eqref{2.6:calka} along the chain $\bbP$, we can conclude that for any $\varepsilon > 0$, there exists a partition $\pi_{\varepsilon}$ of the chain $\bbP$ ($\pi_{\varepsilon} \subset \bbP$) such that for any partition $\pi = (P_0, P_1, \dots, P_n )$ finer than $\pi_{\varepsilon}$ ($\pi_{\varepsilon} \subset \pi$), the following condition holds true:
\begin{equation*}
	\left\| A_S - \sum _{k=1}^n (\Delta P_k) A_S(\Delta P_k) \right\| < \varepsilon.
\end{equation*}
Therefore, in view of \eqref{2.6:rozkl_A_n(z)}, we obtain
\begin{equation*}
	\sum _{k=1}^n (\Delta P_k) A_S(\Delta P_k) =  \sum _{k=1}^n \lambda_k \Delta P_k = \sum _{k=1}^n \lambda_k \Delta E_{\lambda_k},
\end{equation*}
the integral sum in the Lebesgue--Stieltjes integral. Hence, we conclude that the operator $A_S$ admits the integral representation 
\begin{equation*}\label{2.5:calka_1}
	A_S = \int_{\Gamma} \lambda  d E_{\lambda}
\end{equation*}
with respect to the spectral measure $E(\delta)$.
 
Thus, we have proven the following theorem, which contains the conditions under which the block convolution operator is of scalar-type.

\begin{theorem} \label{Thm3.3} Let $A$ be the block convolution operator on $\X$ given by \eqref{2.1:op_splot}, whose elements satisfy \eqref{2.1:war_zb}. If the symbol \eqref{2.1:def_mac} of the operator $A$ has a constant Jordan decomposition at each point $z \in \T$, then the operator $A$ is a spectral operator with respect to the spectral measure $E$ given by \eqref{2.5:miara_spektr_diag}.
\end{theorem}

\begin{corollary} \label{uw_last} Each block convolution operator $A$ on $\X$ satisfying the assumptions of Theorem~\ref{Thm3.3} admits a canonical decomposition of the operator $A$, i.e.,
	\begin{equation*}
		A = A_S + A_N, \qquad A_S  A_N = A_N A_S
	\end{equation*}
	with respect to the spectral measure $E$ given by \eqref{2.5:miara_spektr_diag}, into a scalar--type operator $A_S$, given by \eqref{2.6:A_S_splot}, i.e.,
	\begin{equation*}%\label{2.6:calka}
		A_S = \int_{\Gamma} \lambda  d E_{\lambda},
	\end{equation*}
	and a quasi-nilpotent operator $A_N$, given by \eqref{2.6:A_N_splot}, such that $A_N^{\kappa} = 0$.
\end{corollary}

It is of interest to consider convolution operators involving special blocks.%, such as Toeplitz matrices, Hankel matrices, generalized Jacobi type matrices etc. 
Of particular importance are the operators whose blocks represent Jacobi type cyclic matrices
\begin{equation*}
	B =
	\left[ \begin{array}{cccccc} 
		a_1 & b_1 & 0 &    \cdots & b_n  \\
		c_1 & a_2 & b_2 &   \cdots & 0\\
		 & \ddots & \ddots & \ddots &   \\
			0 & \cdots & c_{n-2}  & a_{n-1} & b_{n-1}\\
		c_n & \cdots & 0  &  c_{n-1} & a_n
	\end{array} \right] 
\end{equation*}	
with complex entries. Here we shall confine ourselves to just one particular case of the $3 \times 3$ cyclic matrices of Jacobi type. %The general case will be discussed in a separate article, which according to our plans, will be published in the near future.

\begin{example}
	Let  $A \in \cB(\elpt)$ be the following convolution operator:
	\begin{equation*}
		A = A_k S^k + A_l S^l + A_mS^m,
	\end{equation*}
	where	
	\begin{equation*}
		A_{k} =
		\left[ \begin{array}{rrr} 
			0 & a & 0   \\
			0 & 0 & a \\
			0 & 0 & 0  
		\end{array} \right], \quad 
		A_l =
		\left[ \begin{array}{rrr} 
			0 & 0 & \alpha   \\
			0 & 0 & 0 \\
			0 & 0 & 0   
		\end{array} \right], \quad 
		A_m =
		\left[ \begin{array}{rrr} 
			0 & 0 & 0   \\
			b & 0 & 0 \\
			0 & b & 0   
		\end{array} \right],
	\end{equation*}	
where $k, l \in \N$ and $m = 3k-2l$ $(k \neq l),$ and $a, b, \alpha \in \C \setminus \{0\}.$
	The matrix-valued function 
	\begin{equation*}
		A(z)=
	\left[ \begin{array}{ccr} 
		0 & az^k & \alpha z^l   \\
		b z^m & 0 & az^k \\
		0 & b z^m & 0   
	\end{array} \right], \quad z \in \T,
	\end{equation*}	
	is the symbol of $A$. Assume that
	\begin{equation*}
		27b\alpha^2=32a^3.
	\end{equation*}	
	For a fixed $z \in \T$,
	\begin{equation*}
	\det (A(z) - \lambda I) = -\left(\lambda - \eta z^{2k-l}\right)^2\left(\lambda + 2\eta z^{2k-l}\right), \quad \eta = -\frac{8a^2}{9\alpha},
	\end{equation*}
so $\lambda_1(z) = \eta z^{2k-l}$ is an eigenvalue of the matrix $A(z)$ with multiplicity $\kappa_1 = 2 $, and  $\lambda_2(z) = -2\eta z^{2k-l}$ is an eigenvalue of $A(z)$ with multiplicity $\kappa_2 = 1 $. The eigenvalues of the matrix $A(z)$ belong to the disjoint circles $\lambda_1(\T)$ and $\lambda_2(\T)$, respectively, where
	\begin{equation*}
		\lambda_1(z) =  \eta z^{2k-l}, \quad \lambda_2(z) = -2\eta z^{2k-l}, \quad z \in \T.
	\end{equation*}	
	The matrix $A(z)$ has, in each point $z \in \T$, the following canonical decomposition		
	\begin{equation*}
		A(z) = A_S(z) + A_N(z),
	\end{equation*}
where
	\begin{equation*}
		A_S(z)  = \left[ \begin{array}{ccc} 
			-\frac{4a^2}{27\alpha}z^{2k-l}  & \frac{10}{9}az^{k} &\frac{25}{24}\alpha z^{l} \\[4pt]
			\frac{2}{3} b z^{m} & \frac{8a^2}{27\alpha}z^{2k-l} & \frac{10}{9}az^{k} \\[4pt]
			\frac{3 \alpha b^2}{8a^2}z^{l+2m-2k} & \frac{2}{3} b z^{m} & -\frac{4a^2}{27\alpha}z^{2k-l}
		\end{array} \right], 
	\end{equation*}
\begin{equation*}
		A_N(z)  = 
 	\left[ \begin{array}{ccc} 
 		\frac{4a^2}{27\alpha}z^{2k-l}  & -\frac{1}{9}az^{k} & -\frac{1}{24}\alpha z^{l} \\[4pt]
 		\frac{1}{3} b z^{m} & -\frac{8a^2}{27\alpha}z^{2k-l} & - \frac{1}{9}az^{k} \\[4pt]
 		-\frac{3 \alpha b^2}{8a^2}z^{l+2m-2k} & \frac{1}{3} b z^{m} & \frac{4a^2}{27\alpha}z^{2k-l}
 	\end{array} \right],
	\end{equation*}
where $\left(A_N(z)\right)^2 = O,$ and
\begin{equation*}
		\Delta P_{1}(z)  =  \left[ \begin{array}{ccc} 
			p_{11} & p_{12}z^{l-k}  & p_{13}z^{2(l-k)} \\[4pt]
			p_{21}z^{k-l} & p_{22} & p_{12}z^{l-k} \\[4pt]
			p_{31}z^{2(k-l)} & p_{21}z^{k-l} & p_{11}
		\end{array} \right], 
	\end{equation*}
\begin{equation*}
		\Delta P_{2}(z)  = 
		\left[ \begin{array}{ccc} 
			1-p_{11} & -p_{12}z^{l-k}  & -p_{13}z^{2(l-k)} \\[4pt]
			-p_{21}z^{k-l} & 1-p_{22} & -p_{12}z^{l-k} \\[4pt]
			-p_{31}z^{2(k-l)} & -p_{21}z^{k-l} & 1-p_{11}
		\end{array} \right],
\end{equation*}
where 
\begin{equation*}
p_{11} = \frac{13}{18}, \ p_{12} = -\frac{5\alpha}{12a}, \ p_{13} = -\frac{25\alpha^2}{64a^2}, \ p_{21} = -\frac{8a}{27\alpha}, \ p_{22} = \frac{5}{9}, \ p_{31} = -\frac{16a^2}{81\alpha^2}.
\end{equation*}

Representing a point $\nu \in \lambda_k(\T)$ as $\nu = \lambda_k(z_{\nu}) = \lambda_k\left(e^{i t_{\nu}}\right)$, where $0 \le t_{\nu}  < 2 \pi$, we shall take the ordering of the points $\nu$ on $\lambda_k(\T)$ corresponding to the increment of the argument $t_\nu$ on the interval $\left[0, 2 \pi\right).$ Hence, 
\begin{equation*}
\alpha_1 = \eta, \quad \alpha_2 = -2\eta, \quad \beta_1 = \eta e^{2\pi i}, \quad \beta_2 = -2\eta e^{2\pi i},
\end{equation*}	
and both contours $\lambda_1(\T)$, $\lambda_2(\T)$  are oriented counterclockwise. 

Let $\delta \in \cB \subset 2^\Gamma$. Then
	\begin{align*}
		E(\delta)(z) & =  \chi_{\delta}\left(\eta z^{2k-l}\right)\Delta P_{1}(z) +  \chi_{\delta}\left(-2\eta z^{2k-l}\right)	\Delta P_{2}(z), \quad z \in \T,
	\end{align*} 
and therefore a spectral measure for  $A$ is expressed as
	\begin{equation*}
		E(\delta) = \sum_{n \in \Z} E_n(\delta)S^n,
	\end{equation*}
	where
\begin{align*}
		& E_n(\delta)  =  \frac{1}{2\pi} \int_0^{2\pi}E(\delta)\left(e^{it}\right) e^{-int} d t, \quad n \in \N.
	\end{align*}

For example, for $\delta = [\mu, \nu) \subset \lambda_1(\T)$, the Fourier coefficients $E_n(\delta)$ have the following form:
	\begin{align*}
		E_n(\delta) & = \frac{1}{2 \pi} \int_{0}^{2\pi} \chi_{\delta}\left(\eta z^{2k-l}\right)\Delta P_{1}\left(e^{it}\right) e^{-int} d t, 
	\end{align*}
i.e., assuming $s=k-l$, we have
\begin{equation*}
	E_n\left([\mu, \nu)\right)  =  \frac{i}{2\pi}
		\left[\begin{array}{lll} 
			\frac{p_{11}}{n}\left(z_{\nu}^{-n} - z_{\mu}^{-n}\right) & \frac{p_{12}}{n+s}\left(z_{\nu}^{-n-s} - z_{\mu}^{-n-s}\right)  & \frac{p_{13}}{n+2s}\left(z_{\nu}^{-n-2s} - z_{\mu}^{-n-2s}\right)\\[6pt]
			\frac{p_{21}}{n-s}\left(z_{\nu}^{-n+s} - z_{\mu}^{-n+s}\right) & \frac{p_{22}}{n}\left(z_{\nu}^{-n} - z_{\mu}^{-n}\right) & \frac{p_{12}}{n+s}\left(z_{\nu}^{-n-s} - z_{\mu}^{-n-s}\right) \\[6pt]
			\frac{p_{31}}{n-2s}\left(z_{\nu}^{-n+2s} - z_{\mu}^{-n+2s}\right) & \frac{p_{21}}{n-s}\left(z_{\nu}^{-n+s} - z_{\mu}^{-n+s}\right) & 	\frac{p_{11}}{n}\left(z_{\nu}^{-n} - z_{\mu}^{-n}\right)
		\end{array} \right]
\end{equation*}
for $n \in \N \setminus \{\pm 2s, \pm s, 0\}$, and
\begin{equation*}
	E_{-2s}\left([\mu, \nu)\right)  =  \frac{i}{2\pi}
	\left[\begin{array}{lll} 
		\frac{p_{11}}{-2s}\left(z_{\nu}^{2s} - z_{\mu}^{2s}\right) & \frac{p_{12}}{-s}\left(z_{\nu}^{s} - z_{\mu}^{s}\right)  & -ip_{13} \left(t_{\nu} - t_{\mu}\right)\\[6pt]
		\frac{p_{21}}{-3s}\left(z_{\nu}^{3s} - z_{\mu}^{3s}\right) & \frac{p_{22}}{-2s}\left(z_{\nu}^{2s} - z_{\mu}^{2s}\right) & \frac{p_{12}}{-s}\left(z_{\nu}^{s} - z_{\mu}^{s}\right) \\[6pt]
		\frac{p_{31}}{-4s}\left(z_{\nu}^{4s} - z_{\mu}^{4s}\right) & \frac{p_{21}}{-3s}\left(z_{\nu}^{3s} - z_{\mu}^{3s}\right) & 	\frac{p_{11}}{-2s}\left(z_{\nu}^{2s} - z_{\mu}^{2s}\right)
	\end{array} \right],
\end{equation*}
\begin{equation*}
	E_{-s}\left([\mu, \nu)\right)  =  \frac{i}{2\pi}
	\left[\begin{array}{lll} 
		\frac{p_{11}}{-s}\left(z_{\nu}^{s} - z_{\mu}^{s}\right) & -ip_{12} \left(t_{\nu} - t_{\mu}\right)  & \frac{p_{13}}{s}\left(z_{\nu}^{-s} - z_{\mu}^{-s}\right) \\[6pt]
		\frac{p_{21}}{-2s}\left(z_{\nu}^{2s} - z_{\mu}^{2s}\right) & \frac{p_{22}}{-s}\left(z_{\nu}^{s} - z_{\mu}^{s}\right) & -ip_{12} \left(t_{\nu} - t_{\mu}\right)  \\[6pt]
		\frac{p_{31}}{-3s}\left(z_{\nu}^{3s} - z_{\mu}^{3s}\right) & \frac{p_{21}}{-2s}\left(z_{\nu}^{2s} - z_{\mu}^{2s}\right) & 	\frac{p_{11}}{-s}\left(z_{\nu}^{s} - z_{\mu}^{s}\right)
	\end{array} \right],
\end{equation*}
\begin{equation*}
	E_{0}\left([\mu, \nu)\right)  =  \frac{i}{2\pi}
	\left[\begin{array}{lll} 
		-ip_{11} \left(t_{\nu} - t_{\mu}\right) & \frac{p_{12}}{s}\left(z_{\nu}^{-s} - z_{\mu}^{-s}\right)  & \frac{p_{13}}{2s}\left(z_{\nu}^{-2s} - z_{\mu}^{-2s}\right) \\[6pt]
		\frac{p_{21}}{-s}\left(z_{\nu}^{s} - z_{\mu}^{s}\right) & -ip_{22} \left(t_{\nu} - t_{\mu}\right) & \frac{p_{12}}{s}\left(z_{\nu}^{-s} - z_{\mu}^{-s}\right)  \\[6pt]
		\frac{p_{31}}{-2s}\left(z_{\nu}^{2s} - z_{\mu}^{2s}\right) & \frac{p_{21}}{-s}\left(z_{\nu}^{s} - z_{\mu}^{s}\right) & 	-ip_{11} \left(t_{\nu} - t_{\mu}\right)
	\end{array} \right],
\end{equation*}
\begin{equation*}
	E_{s}\left([\mu, \nu)\right)  =  \frac{i}{2\pi}
	\left[\begin{array}{lll} 
		\frac{p_{11}}{s}\left(z_{\nu}^{-s} - z_{\mu}^{-s}\right) & \frac{p_{12}}{2s}\left(z_{\nu}^{-2s} - z_{\mu}^{-2s}\right)  & \frac{p_{13}}{3s}\left(z_{\nu}^{-3s} - z_{\mu}^{-3s}\right) \\[6pt]
		-ip_{21} \left(t_{\nu} - t_{\mu}\right) & \frac{p_{22}}{s}\left(z_{\nu}^{-s} - z_{\mu}^{-s}\right) & \frac{p_{12}}{2s}\left(z_{\nu}^{-2s} - z_{\mu}^{-2s}\right) \\[6pt]
		\frac{p_{31}}{-s}\left(z_{\nu}^{s} - z_{\mu}^{s}\right) & -ip_{21} \left(t_{\nu} - t_{\mu}\right) & 	\frac{p_{11}}{s}\left(z_{\nu}^{-s} - z_{\mu}^{-s}\right)
	\end{array} \right],
\end{equation*}
\begin{equation*}
	E_{2s}\left([\mu, \nu)\right)  =  \frac{i}{2\pi}
	\left[\begin{array}{lll} 
		\frac{p_{11}}{2s}\left(z_{\nu}^{-2s} - z_{\mu}^{-2s}\right) & \frac{p_{12}}{3s}\left(z_{\nu}^{-3s} - z_{\mu}^{-3s}\right)  & \frac{p_{13}}{4s}\left(z_{\nu}^{-4s} - z_{\mu}^{-4s}\right)\\[6pt]
		\frac{p_{21}}{s}\left(z_{\nu}^{-s} - z_{\mu}^{-s}\right) & \frac{p_{22}}{2s}\left(z_{\nu}^{-2s} - z_{\mu}^{-2s}\right) & \frac{p_{12}}{3s}\left(z_{\nu}^{-3s} - z_{\mu}^{-3s}\right) \\[6pt]
		-ip_{31} \left(t_{\nu} - t_{\mu}\right) & \frac{p_{21}}{s}\left(z_{\nu}^{-s} - z_{\mu}^{-s}\right) & 	\frac{p_{11}}{2s}\left(z_{\nu}^{-2s} - z_{\mu}^{-2s}\right)
	\end{array} \right].
\end{equation*}
Therefore
\begin{align*}
	E[\mu, \nu) = & E_{-2s}\left([\mu, \nu)\right) \, S^{-2s} + E_{-s}\left([\mu, \nu)\right) \, S^{-s} + E_{0}\left([\mu, \nu)\right) \, I\\
	& + E_{s}\left([\mu, \nu)\right) \, S^{s} + E_{2s}\left([\mu, \nu)\right) \, S^{2s} +  \sum_{n \in \Z \setminus \{\pm 2s, \pm s, 0\}}  E_n\left([\mu, \nu)\right) \, S^n.
	\end{align*}

\end{example}

\bmhead{Acknowledgements}

The author would like to express her sincere gratitude to Professor P.A.~Cojuhari for proposing the problems and for many valuable discussions, comments, and helpful suggestions.

\vskip.3cm
The work of E.Z. was partially supported by the Faculty of Applied Mathematics, AGH University of Krakow, through statutory tasks funded by the subsidy of the Ministry of Science and Higher Education (Poland).

%\noindent
%If any of the sections are not relevant to your manuscript, please include the heading and write `Not applicable' for that section. 

%\bigskip

%\bigskip\noindent
%Springer journals and proceedings: \url{https://www.springer.com/gp/editorial-policies}

%\bigskip\noindent
%Nature Portfolio journals: \url{https://www.nature.com/nature-research/editorial-policies}

%\bigskip\noindent
%\textit{Scientific Reports}: \url{https://www.nature.com/srep/journal-policies/editorial-policies}

%\bigskip\noindent
%BMC journals: \url{https://www.biomedcentral.com/getpublished/editorial-policies}
%\end{flushleft}

%\input sn-mathphys-num.tex

%\input sn-mathphys-num.bbl

%\bibliography{Zalot-bibliography}

\begin{thebibliography}{50}
	\ifx \bisbn   \undefined \def \bisbn  #1{ISBN #1}\fi
	\ifx \binits  \undefined \def \binits#1{#1}\fi
	\ifx \bauthor  \undefined \def \bauthor#1{#1}\fi
	\ifx \batitle  \undefined \def \batitle#1{#1}\fi
	\ifx \bjtitle  \undefined \def \bjtitle#1{#1}\fi
	\ifx \bvolume  \undefined \def \bvolume#1{\textbf{#1}}\fi
	\ifx \byear  \undefined \def \byear#1{#1}\fi
	\ifx \bissue  \undefined \def \bissue#1{#1}\fi
	\ifx \bfpage  \undefined \def \bfpage#1{#1}\fi
	\ifx \blpage  \undefined \def \blpage #1{#1}\fi
	\ifx \burl  \undefined \def \burl#1{\textsf{#1}}\fi
	\ifx \doiurl  \undefined \def \doiurl#1{\url{https://doi.org/#1}}\fi
	\ifx \betal  \undefined \def \betal{\textit{et al.}}\fi
	\ifx \binstitute  \undefined \def \binstitute#1{#1}\fi
	\ifx \binstitutionaled  \undefined \def \binstitutionaled#1{#1}\fi
	\ifx \bctitle  \undefined \def \bctitle#1{#1}\fi
	\ifx \beditor  \undefined \def \beditor#1{#1}\fi
	\ifx \bpublisher  \undefined \def \bpublisher#1{#1}\fi
	\ifx \bbtitle  \undefined \def \bbtitle#1{#1}\fi
	\ifx \bedition  \undefined \def \bedition#1{#1}\fi
	\ifx \bseriesno  \undefined \def \bseriesno#1{#1}\fi
	\ifx \blocation  \undefined \def \blocation#1{#1}\fi
	\ifx \bsertitle  \undefined \def \bsertitle#1{#1}\fi
	\ifx \bsnm \undefined \def \bsnm#1{#1}\fi
	\ifx \bsuffix \undefined \def \bsuffix#1{#1}\fi
	\ifx \bparticle \undefined \def \bparticle#1{#1}\fi
	\ifx \barticle \undefined \def \barticle#1{#1}\fi
	\bibcommenthead
	\ifx \bconfdate \undefined \def \bconfdate #1{#1}\fi
	\ifx \botherref \undefined \def \botherref #1{#1}\fi
	\ifx \url \undefined \def \url#1{\textsf{#1}}\fi
	\ifx \bchapter \undefined \def \bchapter#1{#1}\fi
	\ifx \bbook \undefined \def \bbook#1{#1}\fi
	\ifx \bcomment \undefined \def \bcomment#1{#1}\fi
	\ifx \oauthor \undefined \def \oauthor#1{#1}\fi
	\ifx \citeauthoryear \undefined \def \citeauthoryear#1{#1}\fi
	\ifx \endbibitem  \undefined \def \endbibitem {}\fi
	\ifx \bconflocation  \undefined \def \bconflocation#1{#1}\fi
	\ifx \arxivurl  \undefined \def \arxivurl#1{\textsf{#1}}\fi
	\csname PreBibitemsHook\endcsname
	
	%%% 1
	\bibitem[\protect\citeauthoryear{Dunford}{1958}]{dun2}
	\begin{barticle}
		\bauthor{\bsnm{Dunford}, \binits{N.}}:
		\batitle{A survey of the theory of spectral operators}.
		\bjtitle{Bull. Amer. Math. Soc.}
		\bvolume{64},
		\bfpage{217}--\blpage{274}
		(\byear{1958})
	\end{barticle}
	\endbibitem
	
	%%% 2
	\bibitem[\protect\citeauthoryear{Dunford}{1952}]{dun0}
	\begin{barticle}
		\bauthor{\bsnm{Dunford}, \binits{N.}}:
		\batitle{Spectral theory, {II}. {R}esolutions of the identity}.
		\bjtitle{Pacific J. Math.}
		\bvolume{2},
		\bfpage{559}--\blpage{614}
		(\byear{1952})
	\end{barticle}
	\endbibitem
	
	%%% 3
	\bibitem[\protect\citeauthoryear{Dunford}{1954}]{dun1}
	\begin{barticle}
		\bauthor{\bsnm{Dunford}, \binits{N.}}:
		\batitle{Spectral operators}.
		\bjtitle{Pacific J. Math.}
		\bvolume{4},
		\bfpage{321}--\blpage{354}
		(\byear{1954})
	\end{barticle}
	\endbibitem
	
	%%% 4
	\bibitem[\protect\citeauthoryear{von Neumann}{1929}]{vonNeu0}
	\begin{barticle}
		\bauthor{\bsnm{Neumann}, \binits{J.}}:
		\batitle{Zur {A}lgebra der {F}unktionaloperatoren und {T}heorie der {N}ormalen
			{O}peratoren}.
		\bjtitle{Math. {A}nn.}
		\bvolume{102},
		\bfpage{370}--\blpage{427}
		(\byear{1929}).
		\bcomment{{[}in German{]}}
	\end{barticle}
	\endbibitem
	
	%%% 5
	\bibitem[\protect\citeauthoryear{von Neumann}{1932}]{vonNeu1}
	\begin{bbook}
		\bauthor{\bsnm{Neumann}, \binits{J.}}:
		\bbtitle{{M}athematische {G}rundlagen der {Q}uantenmechanik}.
		\bpublisher{Springer},
		\blocation{Heidelberg}
		(\byear{1932}).
		\bcomment{{[}in German{]}, {E}nglish transl.: {M}athematical {F}oundations of
			{Q}uantum {M}echanics, {P}rinceton {U}niversity {P}ress, {P}rinceton, {N.J.}
			(1955)}
	\end{bbook}
	\endbibitem
	
	%%% 6
	\bibitem[\protect\citeauthoryear{Ionescu~Tulcea}{1961}]{tulcea}
	\begin{barticle}
		\bauthor{\bsnm{Ionescu~Tulcea}, \binits{C.T.}}:
		\batitle{Spectral operators on locally convex spaces}.
		\bjtitle{Bull. {A}mer. {M}ath. {S}oc.}
		\bvolume{67},
		\bfpage{125}--\blpage{128}
		(\byear{1961})
	\end{barticle}
	\endbibitem
	
	%%% 7
	\bibitem[\protect\citeauthoryear{Schaefer}{1959}]{sch0}
	\begin{barticle}
		\bauthor{\bsnm{Schaefer}, \binits{H.H.}}:
		\batitle{A new class of spectral operators}.
		\bjtitle{Pacific {J}. {M}ath.}
		\bvolume{9},
		\bfpage{154}--\blpage{155}
		(\byear{1959})
	\end{barticle}
	\endbibitem
	
	%%% 8
	\bibitem[\protect\citeauthoryear{Schaefer}{1962}]{sch1}
	\begin{barticle}
		\bauthor{\bsnm{Schaefer}, \binits{H.H.}}:
		\batitle{Spectral measures in locally convex algebras}.
		\bjtitle{Acta {M}ath.}
		\bvolume{107},
		\bfpage{125}--\blpage{173}
		(\byear{1962})
	\end{barticle}
	\endbibitem
	
	%%% 9
	\bibitem[\protect\citeauthoryear{Schaefer}{1963}]{sch2}
	\begin{bchapter}
		\bauthor{\bsnm{Schaefer}, \binits{H.H.}}:
		\bctitle{Convex cones and spectral theory}.
		In: \bbtitle{Proc. {S}ympos. {P}ure {M}ath},
		vol. \bseriesno{7},
		pp. \bfpage{451}--\blpage{471}.
		\bpublisher{Amer. {M}ath. {S}oc.},
		\blocation{Providence}
		(\byear{1963})
	\end{bchapter}
	\endbibitem
	
	%%% 10
	\bibitem[\protect\citeauthoryear{Colojoar\u{a}}{1968}]{colo}
	\begin{bbook}
		\bauthor{\bsnm{Colojoar\u{a}}, \binits{I.}}:
		\bbtitle{Elemente de Teorie Spectral\u{a}}.
		\bpublisher{Editura Academiei Rep. Soc. Rom\^{a}nia},
		\blocation{Bucaresti}
		(\byear{1968}).
		\bcomment{{[}in Romanian{]}}
	\end{bbook}
	\endbibitem
	
	%%% 11
	\bibitem[\protect\citeauthoryear{Foia\c{s}}{1963}]{Foias0}
	\begin{barticle}
		\bauthor{\bsnm{Foia\c{s}}, \binits{C.}}:
		\batitle{Spectral maximal spaces and decomposable operators in {B}anach space}.
		\bjtitle{Arch. Math.}
		\bvolume{14},
		\bfpage{341}--\blpage{349}
		(\byear{1963})
	\end{barticle}
	\endbibitem
	
	%%% 12
	\bibitem[\protect\citeauthoryear{Colojoar\u{a} and Foia\c{s}}{1968}]{colo-fo}
	\begin{bbook}
		\bauthor{\bsnm{Colojoar\u{a}}, \binits{I.}},
		\bauthor{\bsnm{Foia\c{s}}, \binits{C.}}:
		\bbtitle{Theory of {G}eneralized {S}pectral {O}perators}.
		\bpublisher{Gordon and Breach},
		\blocation{New {Y}ork}
		(\byear{1968}).
		\bcomment{{[}in Romanian{]}}
	\end{bbook}
	\endbibitem
	
	%%% 13
	\bibitem[\protect\citeauthoryear{Sz{\H{o}}kefalvi-Nagy and
		Foia{\c{s}}}{1967}]{Sz-Nagy-Foias}
	\begin{bbook}
		\bauthor{\bsnm{Sz{\H{o}}kefalvi-Nagy}, \binits{B.}},
		\bauthor{\bsnm{Foia{\c{s}}}, \binits{C.}}:
		\bbtitle{Analyse {H}armoniques des {O}p\'{e}rateurs de {L}'espace De
			{H}ilbert}.
		\bpublisher{Akad. {K}iad{ó}},
		\blocation{Budapest}
		(\byear{1967})
	\end{bbook}
	\endbibitem
	
	%%% 14
	\bibitem[\protect\citeauthoryear{Dunford and Schwartz}{1971}]{dunford3}
	\begin{bbook}
		\bauthor{\bsnm{Dunford}, \binits{N.}},
		\bauthor{\bsnm{Schwartz}, \binits{J.T.}}:
		\bbtitle{Linear {O}perators, {P}art {III}: {S}pectral {O}perators}.
		\bpublisher{Wiley {C}lassics {L}ibrary},
		\blocation{Wiley, {N}ew {Y}ork}
		(\byear{1971})
	\end{bbook}
	\endbibitem
	
	%%% 15
	\bibitem[\protect\citeauthoryear{Livshits}{1954}]{Livsic_1}
	\begin{barticle}
		\bauthor{\bsnm{Livshits}, \binits{M.S.}}:
		\batitle{On the spectral decomposition of linear non-selfadjoint operators}.
		\bjtitle{Mat. Sb.}
		\bvolume{34}(\bissue{76}),
		\bfpage{145}--\blpage{199}
		(\byear{1954}).
		\bcomment{English transl. in: {A}mer. {M}ath. {S}oc. {T}ransl. \textbf{5} (2)
			67--114 (1957)}
	\end{barticle}
	\endbibitem
	
	%%% 16
	\bibitem[\protect\citeauthoryear{Brodski\v{i}}{1971}]{Brodskii}
	\begin{bchapter}
		\bauthor{\bsnm{Brodski\v{i}}, \binits{M.S.}}:
		\bctitle{Triangular and {J}ordan {R}epresentations of {L}inear {O}perators}.
		In: \bbtitle{Transl. {M}ath. {M}onographs},
		vol. \bseriesno{32}.
		\bpublisher{Amer. {M}ath. {S}oc.},
		\blocation{Providence, {R. I.}}
		(\byear{1971})
	\end{bchapter}
	\endbibitem
	
	%%% 17
	\bibitem[\protect\citeauthoryear{Brodski\v{i} et~al.}{1969}]{BrodskiiGokKr}
	\begin{barticle}
		\bauthor{\bsnm{Brodski\v{i}}, \binits{V.M.}},
		\bauthor{\bsnm{Gokhberg}, \binits{I.T.}},
		\bauthor{\bsnm{Krein}, \binits{M.G.}}:
		\batitle{General theorems on triangular representations of linear operators and
			multiplications of their characteristic functions}.
		\bjtitle{Funktsional. Anal. i Prilozhen.}
		\bvolume{3:4},
		\bfpage{1}--\blpage{27}
		(\byear{1969}).
		\bcomment{Transl: Funct. Anal. Appl., \textbf{3:4}, 255--276 (1969)}
	\end{barticle}
	\endbibitem
	
	%%% 18
	\bibitem[\protect\citeauthoryear{Gohberg and Krein}{1970}]{gohkrein_1}
	\begin{bchapter}
		\bauthor{\bsnm{Gohberg}, \binits{I.}},
		\bauthor{\bsnm{Krein}, \binits{M.G.}}:
		\bctitle{Theory and {A}pplications of {V}olterra {O}perators in {H}ilbert
			{S}pace},
		vol. \bseriesno{24}.
		\bpublisher{{A}mer. {M}ath. {S}oc.},
		\blocation{Providence, {R}. {I}.}
		(\byear{1970})
	\end{bchapter}
	\endbibitem
	
	%%% 19
	\bibitem[\protect\citeauthoryear{Gohberg et~al.}{1993}]{gohgold}
	\begin{bchapter}
		\bauthor{\bsnm{Gohberg}, \binits{I.}},
		\bauthor{\bsnm{Goldberg}, \binits{S.}},
		\bauthor{\bsnm{Kaashoek}, \binits{M.A.}}:
		\bctitle{Classes of {L}inear {O}perators},
		vol. \bseriesno{{II}}.
		\bpublisher{Birkh{\"{a}}user},
		\blocation{Basel}
		(\byear{1993})
	\end{bchapter}
	\endbibitem
	
	%%% 20
	\bibitem[\protect\citeauthoryear{Burnap and Zweifel}{1986}]{Bur-Zwei}
	\begin{barticle}
		\bauthor{\bsnm{Burnap}, \binits{C.}},
		\bauthor{\bsnm{Zweifel}, \binits{P.F.}}:
		\batitle{A note on the spectral theorem}.
		\bjtitle{Integral Equations Operator Theory}
		\bvolume{9}(\bissue{3}),
		\bfpage{305}--\blpage{324}
		(\byear{1986})
	\end{barticle}
	\endbibitem
	
	%%% 21
	\bibitem[\protect\citeauthoryear{Cojuhari and Stochel}{2009}]{CojStoch1}
	\begin{barticle}
		\bauthor{\bsnm{Cojuhari}, \binits{A.}},
		\bauthor{\bsnm{Stochel}, \binits{J.}}:
		\batitle{An integral representation for general operators in {B}anach spaces}.
		\bjtitle{Int. J. Pure Appl. Math.}
		\bvolume{54}(\bissue{3}),
		\bfpage{451}--\blpage{465}
		(\byear{2009})
	\end{barticle}
	\endbibitem
	
	%%% 22
	\bibitem[\protect\citeauthoryear{Cojuhari and Stochel}{2012}]{CojStoch2}
	\begin{barticle}
		\bauthor{\bsnm{Cojuhari}, \binits{A.}},
		\bauthor{\bsnm{Stochel}, \binits{J.}}:
		\batitle{A spectral representation for bounded non-selfadjoint operators}.
		\bjtitle{Complex Anal. Oper. Theory}
		\bvolume{6}(\bissue{3}),
		\bfpage{819}--\blpage{828}
		(\byear{2012})
	\end{barticle}
	\endbibitem
	
	%%% 23
	\bibitem[\protect\citeauthoryear{Zalot and Majdak}{2014}]{zalot}
	\begin{barticle}
		\bauthor{\bsnm{Zalot}, \binits{E.}},
		\bauthor{\bsnm{Majdak}, \binits{W.}}:
		\batitle{Spectral representations for a class of banded {J}acobi-type
			matrices}.
		\bjtitle{Opuscula {M}ath.}
		\bvolume{34}(\bissue{4}),
		\bfpage{871}--\blpage{887}
		(\byear{2014})
	\end{barticle}
	\endbibitem
	
	%%% 24
	\bibitem[\protect\citeauthoryear{Rosenblum}{1960}]{Rosenblum_1}
	\begin{barticle}
		\bauthor{\bsnm{Rosenblum}, \binits{M.}}:
		\batitle{The absolute continuity of {T}oeplitz matrices}.
		\bjtitle{Pacific {J}. {M}ath.}
		\bvolume{10},
		\bfpage{987}--\blpage{996}
		(\byear{1960})
	\end{barticle}
	\endbibitem
	
	%%% 25
	\bibitem[\protect\citeauthoryear{Rosenblum}{1965}]{Rosenblum_2}
	\begin{barticle}
		\bauthor{\bsnm{Rosenblum}, \binits{M.}}:
		\batitle{A concrete spectral theory for selfadjoint {T}oeplitz operators}.
		\bjtitle{Amer. {J}. {M}ath.}
		\bvolume{87},
		\bfpage{709}--\blpage{718}
		(\byear{1965})
	\end{barticle}
	\endbibitem
	
	%%% 26
	\bibitem[\protect\citeauthoryear{Rodman}{1984}]{Rodman}
	\begin{barticle}
		\bauthor{\bsnm{Rodman}, \binits{L.}}:
		\batitle{On the structure of selfadjoint {T}oeplitz operators with rational
			symbol}.
		\bjtitle{Proc. Amer. Math. Soc.}
		\bvolume{92},
		\bfpage{487}--\blpage{494}
		(\byear{1984})
	\end{barticle}
	\endbibitem
	
	%%% 27
	\bibitem[\protect\citeauthoryear{Clancey and Rodman}{1983}]{ClanceyRodman}
	\begin{barticle}
		\bauthor{\bsnm{Clancey}, \binits{K.}},
		\bauthor{\bsnm{Rodman}, \binits{L.}}:
		\batitle{Eigenspaces of families of {T}oeplitz operators with rational
			symbols}.
		\bjtitle{Manuscripta Math.}
		\bvolume{45}(\bissue{2}),
		\bfpage{1}--\blpage{12}
		(\byear{1983})
	\end{barticle}
	\endbibitem
	
	%%% 28
	\bibitem[\protect\citeauthoryear{Vreugdenhil}{1991}]{Vreugdenhil_1}
	\begin{barticle}
		\bauthor{\bsnm{Vreugdenhil}, \binits{R.}}:
		\batitle{Spectral theory of selfadjoint {W}iener-{H}opf operators with rational
			symbols}.
		\bjtitle{Oper. {T}heory: {A}dv. and {A}ppl.}
		\bvolume{50},
		\bfpage{317}--\blpage{370}
		(\byear{1991})
	\end{barticle}
	\endbibitem
	
	%%% 29
	\bibitem[\protect\citeauthoryear{Vreugdenhil}{1994}]{Vreugdenhil_2}
	\begin{barticle}
		\bauthor{\bsnm{Vreugdenhil}, \binits{R.}}:
		\batitle{The resolution of the identity for selfadjoint {T}oeplitz operators
			with rational matrix symbol}.
		\bjtitle{Integral {E}quations and {O}perator {T}heory}
		\bvolume{20},
		\bfpage{449}--\blpage{490}
		(\byear{1994})
	\end{barticle}
	\endbibitem
	
	%%% 30
	\bibitem[\protect\citeauthoryear{Vreugdenhil}{1991}]{Vreugdenhil_3}
	\begin{bchapter}
		\bauthor{\bsnm{Vreugdenhil}, \binits{R.}}:
		\bctitle{Spectral theory of selfadjoint {W}iener-{H}opf operators with rational
			symbols}.
		In: \bbtitle{Topics in Matrix and Operator Theory: Workshop on Matrix and
			Operator Theory Rotterdam (The Netherlands), June 26--29, 1989},
		pp. \bfpage{317}--\blpage{370}
		(\byear{1991}).
		\bcomment{Springer}
	\end{bchapter}
	\endbibitem
	
	%%% 31
	\bibitem[\protect\citeauthoryear{Vreugdenhil}{1990}]{Vreugdenhil_4}
	\begin{bchapter}
		\bauthor{\bsnm{Vreugdenhil}, \binits{R.}}:
		\bctitle{Spectral theory of selfadjoint {W}iener-{H}opf and {T}oeplitz
			operators with rational symbols}.
		In: \bbtitle{PhD Thesis}.
		\bpublisher{Vrije Universiteit},
		\blocation{Amsterdam}
		(\byear{1990})
	\end{bchapter}
	\endbibitem
	
	%%% 32
	\bibitem[\protect\citeauthoryear{Vreugdenhil}{1996}]{Vreugdenhil_5}
	\begin{barticle}
		\bauthor{\bsnm{Vreugdenhil}, \binits{R.}}:
		\batitle{Diagonalization of the absolute continuous component of selfadjoint
			{T}oeplitz operators with rational matrix symbols}.
		\bjtitle{Integral {E}quations and {O}perator {T}heory}
		\bvolume{26},
		\bfpage{476}--\blpage{501}
		(\byear{1996})
	\end{barticle}
	\endbibitem
	
	%%% 33
	\bibitem[\protect\citeauthoryear{Böttcher and Silbermann}{1990}]{bottcher}
	\begin{bbook}
		\bauthor{\bsnm{Böttcher}, \binits{A.}},
		\bauthor{\bsnm{Silbermann}, \binits{B.}}:
		\bbtitle{Analysis of {T}oeplitz {O}perators}.
		\bpublisher{{S}pringer--{V}erlag},
		\blocation{Heidelberg}
		(\byear{1990})
	\end{bbook}
	\endbibitem
	
	%%% 34
	\bibitem[\protect\citeauthoryear{Böttcher and Grudsky}{2005}]{bott_gruds}
	\begin{bbook}
		\bauthor{\bsnm{Böttcher}, \binits{A.}},
		\bauthor{\bsnm{Grudsky}, \binits{S.M.}}:
		\bbtitle{{S}pectral {P}roperties of {B}anded {T}oeplitz {M}atrices}.
		\bpublisher{{S}ociety for {I}ndustrial and {A}pplied {M}athematics},
		\blocation{Philadelphia}
		(\byear{2005}).
		\doiurl{10.1137/1.9780898717853} .
		\burl{https://epubs.siam.org/doi/abs/10.1137/1.9780898717853}
	\end{bbook}
	\endbibitem
	
	%%% 35
	\bibitem[\protect\citeauthoryear{Zalot}{2022}]{zalot2}
	\begin{barticle}
		\bauthor{\bsnm{Zalot}, \binits{E.}}:
		\batitle{Spectral resolutions for non-self-adjoint block convolution
			ope\-rators}.
		\bjtitle{Opuscula {M}ath.}
		\bvolume{42}(\bissue{3}),
		\bfpage{459}--\blpage{487}
		(\byear{2022})
	\end{barticle}
	\endbibitem
	
	%%% 36
	\bibitem[\protect\citeauthoryear{Zalot}{2025a}]{zalot3}
	\begin{barticle}
		\bauthor{\bsnm{Zalot}, \binits{E.}}:
		\batitle{{N}on-self-adjoint block convolution operators of scalar type}.
		\bjtitle{Complex {A}nal. {O}per. {T}heory}
		\bvolume{19}(\bissue{5}),
		\bfpage{110}
		(\byear{2025})
	\end{barticle}
	\endbibitem
	
	%%% 37
	\bibitem[\protect\citeauthoryear{Zalot}{2025b}]{zalot4}
	\begin{barticle}
		\bauthor{\bsnm{Zalot}, \binits{E.}}:
		\batitle{{S}pectral resolutions for non-self-adjoint circulant convolution
			operators}.
		\bjtitle{{R}esults in {M}athematics}
		\bvolume{80}(\bissue{6}),
		\bfpage{173}
		(\byear{2025})
	\end{barticle}
	\endbibitem
	
	%%% 38
	\bibitem[\protect\citeauthoryear{Na{\"{\i}}man}{1964}]{naiman}
	\begin{barticle}
		\bauthor{\bsnm{Na{\"{\i}}man}, \binits{P.B.}}:
		\batitle{On the spectral theory of the non-symetric periodic {J}acobi
			matrices}.
		\bjtitle{Notes of the {F}aculty of {M}ath. and {M}ech. of {K}harkov's {S}tate
			{U}niversity and of {K}harkov's {M}ath. {S}ociety}
		\bvolume{30},
		\bfpage{138}--\blpage{151}
		(\byear{1964}).
		\bcomment{{[}in Russian{]}}
	\end{barticle}
	\endbibitem
	
	%%% 39
	\bibitem[\protect\citeauthoryear{Na{\"{\i}}man}{1963}]{naiman-1}
	\begin{barticle}
		\bauthor{\bsnm{Na{\"{\i}}man}, \binits{P.B.}}:
		\batitle{On the spectral theory of non-hermitian periodic {J}acobi matrices}.
		\bjtitle{{D}okl. {A}kad. {N}auk {U}kr. {RSR}}
		\bvolume{10},
		\bfpage{1307}--\blpage{1311}
		(\byear{1963}).
		\bcomment{{[}in Ukrainian{]}}
	\end{barticle}
	\endbibitem
	
	%%% 40
	\bibitem[\protect\citeauthoryear{Na{\"{\i}}man}{1962}]{naiman-2}
	\begin{barticle}
		\bauthor{\bsnm{Na{\"{\i}}man}, \binits{P.B.}}:
		\batitle{On the theory of periodic and limit-periodic {J}acobi matrices}.
		\bjtitle{{D}okl. {A}kad. {N}auk}
		\bvolume{143}(\bissue{2}),
		\bfpage{277}--\blpage{279}
		(\byear{1962}).
		\bcomment{{[}in Russian{]}}
	\end{barticle}
	\endbibitem
	
	%%% 41
	\bibitem[\protect\citeauthoryear{Glazman}{1963}]{Glaz}
	\begin{botherref}
		\oauthor{\bsnm{Glazman}, \binits{I.M.}}:
		Direct methods of qualitative spectral analysis of singular differential
		operators.
		Fiz.-Mat.
		(1963).
		{[}in Russian{]}, English by Israel Program for Scientific Translation, 1965.
	\end{botherref}
	\endbibitem
	
	%%% 42
	\bibitem[\protect\citeauthoryear{Cojuhari}{2007}]{cojuhari}
	\begin{botherref}
		\oauthor{\bsnm{Cojuhari}, \binits{P.A.}}:
		On the spectrum of a class of block {J}acobi matrices, operator theory,
		structured matrices, and dilations.
		Theta Ser. Adv. Math.,
		137--152
		(2007)
	\end{botherref}
	\endbibitem
	
	%%% 43
	\bibitem[\protect\citeauthoryear{Cojuhari}{2009}]{cojuhari2}
	\begin{barticle}
		\bauthor{\bsnm{Cojuhari}, \binits{P.A.}}:
		\batitle{Discrete spectrum in the gaps for perturbations of periodic {J}acobi
			matrices}.
		\bjtitle{J. Comput. Appl. Math.}
		\bvolume{225}(\bissue{2}),
		\bfpage{374}--\blpage{386}
		(\byear{2009})
	\end{barticle}
	\endbibitem
	
	%%% 44
	\bibitem[\protect\citeauthoryear{Pettis}{1938}]{pettis_1}
	\begin{barticle}
		\bauthor{\bsnm{Pettis}, \binits{B.J.}}:
		\batitle{On integration in vector spaces}.
		\bjtitle{Trans. {A}mer. {M}ath. {S}oc.}
		\bvolume{44},
		\bfpage{277}--\blpage{304}
		(\byear{1938})
	\end{barticle}
	\endbibitem
	
	%%% 45
	\bibitem[\protect\citeauthoryear{Diestel and Faires}{1974}]{DiestelFaires}
	\begin{barticle}
		\bauthor{\bsnm{Diestel}, \binits{J.}},
		\bauthor{\bsnm{Faires}, \binits{B.}}:
		\batitle{On vector measures}.
		\bjtitle{Trans. Amer. Math. Soc.}
		\bvolume{198},
		\bfpage{57}--\blpage{61}
		(\byear{1974})
	\end{barticle}
	\endbibitem
	
	%%% 46
	\bibitem[\protect\citeauthoryear{Kupka}{1978}]{kupka}
	\begin{barticle}
		\bauthor{\bsnm{Kupka}, \binits{J.}}:
		\batitle{The {C}arath\'{e}odory extension theorem for vector valued measures}.
		\bjtitle{{P}roc. {A}mer. {M}ath. {S}oc.}
		\bvolume{72}(\bissue{2}),
		\bfpage{57}--\blpage{61}
		(\byear{1978})
	\end{barticle}
	\endbibitem
	
	%%% 47
	\bibitem[\protect\citeauthoryear{Halmos}{1974}]{halmos}
	\begin{bbook}
		\bauthor{\bsnm{Halmos}, \binits{P.R.}}:
		\bbtitle{Measure {T}heory}.
		\bpublisher{Springer},
		\blocation{{N}ew {Y}ork}
		(\byear{1974})
	\end{bbook}
	\endbibitem
	
	%%% 48
	\bibitem[\protect\citeauthoryear{Horn and Johnson}{1985}]{horn}
	\begin{bbook}
		\bauthor{\bsnm{Horn}, \binits{R.A.}},
		\bauthor{\bsnm{Johnson}, \binits{C.R.}}:
		\bbtitle{Matrix {A}nalysis}.
		\bpublisher{Cambridge University Press},
		\blocation{{C}ambridge}
		(\byear{1985})
	\end{bbook}
	\endbibitem
	
	%%% 49
	\bibitem[\protect\citeauthoryear{Ostrowski}{1960}]{ostrowski}
	\begin{bchapter}
		\bauthor{\bsnm{Ostrowski}, \binits{A.M.}}:
		\bctitle{Solution of {E}quations and {S}ystems of {E}quations}.
		In: \bbtitle{{P}ure and {A}pplied {M}athematics},
		vol. \bseriesno{9}.
		\bpublisher{{A}cademic {P}ress},
		\blocation{{N}ew {Y}ork, {L}ondon}
		(\byear{1960})
	\end{bchapter}
	\endbibitem
	
	%%% 50
	\bibitem[\protect\citeauthoryear{Rellich}{1969}]{rellich}
	\begin{bbook}
		\bauthor{\bsnm{Rellich}, \binits{F.}}:
		\bbtitle{Perturbation {T}heory of {E}igenvalue {P}roblems}.
		\bpublisher{{CRC} {P}ress},
		\blocation{New {Y}ork, {L}ondon, {P}aris}
		(\byear{1969})
	\end{bbook}
	\endbibitem
	
\end{thebibliography}



\end{document}